\documentclass[journal]{IEEEtran}
\usepackage{amsthm}
\usepackage{cite}
\usepackage{amsmath,amssymb,amsfonts}
\usepackage{algorithm}
\usepackage{algorithmic}
\usepackage{graphicx}
\usepackage{hyperref}
\usepackage{mathtools}
\usepackage{bbm}
\usepackage{mathrsfs}
\usepackage{ulem}
\hypersetup{hidelinks=true}

\newcommand{\sA}{\mathcal{A}}
\newcommand{\sB}{\mathcal{B}}

\newcommand{\sD}{\mathcal{D}}
\newcommand{\sE}{\mathcal{E}}

\newcommand{\sR}{\mathcal{R}}

\newcommand{\sU}{\mathcal{U}}
\newcommand{\sV}{\mathcal{V}}
\newcommand{\sX}{\mathcal{X}}
\newcommand{\sY}{\mathcal{Y}}

\newcommand{\E}{\mathbb{E}}

\newcommand{\N}{\mathbb{N}}

\newcommand{\R}{\mathbb{R}}

\newcommand{\bv}[1]{\mathbf{#1}}
\newcommand{\statecost}[1]{c_{#1}^{(x)}\left(\bv{x}_{#1}\right)}
\newcommand{\actioncost}[1]{c_{#1}^{(u)}\left(\bv{u}_{#1}\right)}
\newcommand{\statecostexpectation}[1]{c_{#1}^{(x)}\left(\bv{X}_{#1}\right)}
\newcommand{\actioncostexpectation}[1]{c_{#1}^{(u)}\left(\bv{U}_{#1}\right)}

\newcommand{\Vx}[2]{V_{\alpha}\left(\bv{x}_{k-1},\bv{u}_k\right)}
\newcommand{\Wx}[2]{W_{\alpha}\left(\bv{x}_{k-1},\bv{u}_k\right)}
\newcommand{\Vxtilde}[2]{\tilde{V}_{\alpha}\left(\bv{x}_{k-1},\bv{u}_k\right)}
\newcommand{\Mx}[2]{M\left(\bv{x}_{k-1},\bv{u}_k\right)}

\newcommand{\ratio}[2]{r_{{#1}\mid{#2}}}

\newcommand{\optimalratio}[2]{r^{\star}_{{#1}\mid{#2}}}

\newcommand{\jointxu}[2]{p_{{#1}}\left(\bv{x}_{{#1}},\bv{u}_{{#1}}\mid \bv{x}_{{#2}} \right)}
\newcommand{\shortjointxu}[2]{p_{{#1}\mid{#2}}}
\newcommand{\refjointxu}[2]{q_{{#1}}\left(\bv{x}_{{#1}},\bv{u}_{{#1}}\mid \bv{x}_{{#2}} \right)}
\newcommand{\shortrefjointxu}[2]{q_{{#1}\mid{#2}}}

\newcommand{\plant}[2]{p_{{#1}} \left(\bv{x}_{{#1}}\mid \bv{x}_{{#2}}, \bv{u}_{{#1}} \right)}
\newcommand{\shortplant}[2]{p_{{#1}\mid{#2}}^{(x)}}
\newcommand{\refplant}[2]{q_{{#1}} \left(\bv{x}_{{#1}}\mid \bv{x}_{{#2}}, \bv{u}_{{#1}} \right)}
\newcommand{\shortrefplant}[2]{q_{{#1}\mid{#2}}^{(x)}}
\newcommand{\nominalplant}[2]{\bar{q}_{{#1}} \left(\bv{x}_{{#1}}\mid \bv{x}_{{#2}}, \bv{u}_{{#1}} \right)}
\newcommand{\shortnominalplant}[2]{\bar{q}_{{#1}\mid{#2}}^{(x)}}

\newcommand{\policy}[2]{p_{{#1}}\left(\bv{u}_{{#1}}\mid \bv{x}_{{#2}} \right)}
\newcommand{\shortpolicy}[2]{p_{{#1}\mid{#2}}^{(u)}}
\newcommand{\refpolicy}[2]{q_{{#1}}\left(\bv{u}_{{#1}}\mid \bv{x}_{{#2}} \right)}
\newcommand{\shortrefpolicy}[2]{q_{{#1}\mid{#2}}^{(u)}}

\newcommand{\optimalpolicy}[2]{p^{\star}_{{#1}} \left(\bv{u}_{{#1}}\mid \bv{x}_{{#2}} \right)}
\newcommand{\shortoptimalpolicy}[2]{p_{{#1}\mid{#2}}^{(u),\star}}

\newcommand{\ball}[2]{\sB_{\eta}\bigl(\shortnominalplant{#1}{#2}\bigr)}

\newcommand{\KL}{\text{KL}}

\newcommand{\radius}[2]{\eta_{#1}\left(\bv{x}_{#2},\bv{u}_{#1}\right)}

\newcommand{\DKL}[2]{{D}_{\KL}\left(#1\mid \mid #2 \right)}

\newtheorem{theorem}{Theorem}[section]

\newtheorem{corollary}{Corollary}[section]

\newtheorem{definition}{Definition}[section]

\newtheorem{lemma}{Lemma}[section]

\newtheorem{problem}{Problem}[section]

\newtheorem{remark}{Remark}[section]

\newtheorem{assumption}{Assumption}[section]

\DeclareMathOperator{\argmin}{\operatorname{arg min}}

\newcommand{\ratioLO}[3]{\tilde{r}^{#1}_{#2 \mid #3}}

\newcommand{\dimx}{{n_x}}
\newcommand{\dimu}{{n_u}}

\newcommand{\Borel}{\bar{\sB}}
\newcommand{\optimalshortrefplant}[2]{q_{{#1}\mid{#2}}^{(x),\star}}
\newcommand{\gapk}{\gamma_k}

\newcommand{\PAccumulation}[3]{\bar{r}^{#1}_{#2 \mid #3}}
\newcommand{\sratio}[2]{s_{{#1}\mid{#2}}}

\newcommand{\radiusBV}[2]{\theta_{#1}\left(\bv{x}_{#2},\bv{u}_{#1}\right)}

\newcommand{\Polyshortrefplant}[3]{q_{{#1}\mid{#2},#3}^{(x)}}
\newcommand{\Polyratio}[3]{r_{{#1}\mid{#2},#3}}
\begin{document}

\title{Distributionally Robust Free-Energy Policies under Generative Model Ambiguity}

\author{Caio César Graciani Rodrigues$^{a,\star}$, \and Francesca Rossi$^{a,\star}$, \and Allahkaram Shafiei$^{b}$, \and and Giovanni Russo$^{c,\dag}$%
\thanks{$^{a}$ Modeling and Engineering Risk and Complexity, Scuola Superiore Meridionale, Via Mezzocannone, 4 80134 Naples, Italy. {\tt\small{\{c.graciani, f.rossi\}}@ssmeridionale.it}}
\thanks{$^{b}$ Artificial Intelligence Center, Czech Technical University Prague, Charles Square, 13, Prague 2, Czech Republic. {\tt\small{shafiall@fel.cvut.cz}}}
\thanks{$^{c}$ Department of Information and Electric Engineering \& Applied Mathematics, University of Salerno,  Via Giovanni Paolo II, 132, 84084, Salerno,  Italy. {\tt\small{giovarusso@ssmeridionale.it}}}
\thanks{$^\star$  joint first authors. $^\dag$ corresponding author. A preliminary version of some of the results of this paper can be found in~\cite{AS_CCR_GR_26}.}}

\maketitle

\begin{abstract}
Several decision-making frameworks rely on minimizing variational free energy, which combines an expected cost with discrepancy from a reference/generative probability density. Despite its central role in policy synthesis, this density may be imperfectly known or inferred from corrupted data. To handle generative model ambiguity, we formulate policy synthesis for nonlinear, non-stationary stochastic systems as a distributionally robust decision-making problem in probability space, minimizing free energy against an adversarial set of  transition densities. The cost can be nonconvex in states and actions. We establish a weakly dominant strategy for the adversary, enabling bi-level optimization, and prove saddle-point existence. We characterize the optimal policy, showing that it involves solving an infinite-dimensional nonconvex problem. For this problem, we show existence of a global minimizer and equivalence to concave minimization over likelihood ratios. Exploiting concavity, we develop a Frank–Wolfe algorithm and establish convergence to stationary solutions with an $\mathcal{O}(1/N)$ best-iterate rate for the Frank–Wolfe gap. Further, for polytopic ambiguity sets, we characterize local optimality of terminal iterates and give necessary and sufficient conditions for termination at local minimizers. We illustrate the effectiveness of our results via simulations.
\end{abstract}

\section{Introduction}

Several decision-making frameworks across control, learning and neuroscience involve minimizing variational free-energy functionals~\cite{Shafiei2025,ET:09,FRISTON2009293}. In these frameworks an expected cost is balanced against the Kullback--Leibler divergence between a policy-induced density and a reference (generative) density. The latter encodes prior information or desired behaviors, enabling their incorporation into policy synthesis.
When learned from data, however, the generative model may be affected by epistemic uncertainty or adversarial contamination.
A key challenge is then to synthesize policies with a priori robustness guarantees against these generative model ambiguities. Motivated by this, we formulate policy synthesis as a distributionally robust decision-making problem in the probability space and show that the optimal policy can be computed via a bi-level optimization approach that involves solving a concave minimization problem over likelihood ratios. We then introduce a Frank–Wolfe algorithm, establishing convergence to the stationary solutions of the concave problem and give necessary and sufficient conditions for termination at strict local minima under polytopic ambiguity sets.

\subsubsection*{Related works} Kullback--Leibler divergence and free-energy minimization play a central role in linearly-solvable optimal control~\cite{ET:09,PG_MR_RW:14}, probabilistic control~\cite{MK_TG_06,DG_GR:22}, control-as-inference~\cite{HK_VG_MO:12}, control schemes based on path integrals~\cite{ET_ET:12}, Schr\"odinger bridges~\cite{YC_TG_MP:15}, entropy-regularized learning and optimal control~\cite{Berrueta2024,EG_HJ_CDV_GR:25,ZamanEtAl2024}. See also~\cite{VP_ET:26,ML_FB_SB:26} for related information-theoretic formulations and their connections with control. The synthesis of distributionally robust free-energy policies was investigated in~\cite{Shafiei2025}, with applications to learning-based robotic control~\cite{jesawada2026learningbasedrobustcontrolunifying}.
These works do not consider ambiguity sets of generative transition densities.

Distributionally robust optimization (DRO) has been extensively investigated in data-driven decision-making, see, e.g.,~\cite{VanParys2021}.
In control, DRO formulations have been developed for constrained stochastic linear systems under moment-based ambiguity~\cite{BVP_DK_PG_MM:15}, and for linear-quadratic Gaussian control under relative-entropy-based~\cite{IP_MJ_PD:00,LF_AF_MZ:25} 
and Wasserstein ambiguity sets~\cite{10.5555/3666122.3666939,AS_NL_FD_RDA_AT:26}. Ambiguity sets based on $f$-divergences have also been considered in distributionally robust games, see, e.g.,~\cite{BausoGaoTembine2017}.
Related developments include distributionally robust control with Sinkhorn ambiguity sets~\cite{CesconMartinFerrariTrecate2025Sinkhorn}, distributionally robust model predictive control~\cite{10753052,10383526}, infinite-horizon control~\cite{JSB_AM_JL_FD_GFT_25},  and learning-based control using probabilistic ensembles~\cite{HJ_AA_DDV_GR_CDV_25}.
A common DRO formulation minimizes the worst-case expected cost, which is linear in the adversarial distribution for a fixed decision.
Here, instead, the uncertain generative density enters the second argument of the Kullback--Leibler divergence in the objective, giving rise to an adversarial maximization problem with a convex objective.

DRO formulations with objectives that are nonlinear in the adversarial distribution have also been investigated. For example,~\cite{Sheriff2024} 
considers infinite-dimensional DRO problems involving  the maximization of concave risk measures.
Related developments include convex reformulations of distributionally robust estimation problems~\cite{ShafieezadehAbadehEtAl2018Kalman} and Frank--Wolfe methods for optimization in the  space of probability measures~\cite{Sheriff2024,kent2021modified}. 
In finite-dimensional spaces, Frank--Wolfe methods have been investigated for nonconvex optimization~\cite{LacosteJulien2016}, including convex maximization~\cite{Journee2010} and difference-of-convex optimization, with guarantees under piecewise star-convexity~\cite{millan2026frank}. More broadly, convergence to stationary solutions is a standard convergence guarantee, see, e.g.,~\cite{NotarnicolaEtAl2021,XuEtAl2024,HuangLiPu2024}.
Here, we adopt a full-step Frank--Wolfe scheme for the infinite-dimensional concave minimization arising from generative model ambiguity.
We establish convergence properties in the likelihood-ratio space and characterize strict local optimality of terminal iterates under polytopic ambiguity sets.

\subsubsection*{Contributions} In the context of the above literature, our main contributions are summarized as follows. First, we introduce a distributionally robust free-energy minimization formulation for policy synthesis under generative model ambiguity.
The formulation accommodates nonlinear, non-stationary stochastic dynamics and does not require the cost to be convex in the state and action.
In this broad setting, we establish the existence of a  worst-case generative, adversarial, transition density that is independent of the agent's policy, yielding a weakly dominant strategy for the adversary and enabling a bi-level optimization approach.
We derive an explicit expression for the unique optimal policy, which retains the exponential form of nominal free-energy policies, and establish the existence of a saddle point. 
Second, differently from the linear and concave maximization problems commonly encountered in DRO, we show that the adversarial generative transition density can be computed by minimizing a concave functional over a compact convex set of likelihood ratios in an infinite-dimensional space. We establish the existence of a global minimizer and characterize the continuity and differentiability properties that underpin the subsequent algorithmic analysis. Third, exploiting concavity, we adopt a full-step Frank--Wolfe scheme to address the resulting optimization problem. We establish well-posedness of the linearized subproblems, monotonic convergence of the objective values, stationarity of every accumulation point and an $\mathcal{O}(1/N)$ best-iterate rate for the Frank--Wolfe gap. Remarkably, this rate recovers the one established for concave minimization in finite-dimensional spaces~\cite[Theorem 1]{Journee2010}. Our analysis extends the convergence guarantees of~\cite{Journee2010} to an infinite-dimensional likelihood-ratio setting. Exploiting concavity, we recover the above rate without the piecewise star-convexity assumptions underlying the results in~\cite{millan2026frank}. Moreover, for polytopic ambiguity sets, we characterize strict local optimality of terminal iterates, establish finite termination under vertex initialization and selection, and derive necessary and sufficient conditions for termination at strict local minimizers.  Finally, we embed our results into a policy synthesis procedure and assess its effectiveness via simulation experiments  involving rover navigation with a generative model learned from progressively contaminated demonstrations.
The documented code is openly available~\cite{FR:26_github}.
An early version of the formulation and some preliminary results without full proofs can be found in~\cite{AS_CCR_GR_26}.

\section{Mathematical background\label{sec:notation}}

Sets and cost functionals are in {\em calligraphic} characters and vectors in {\bf bold}.
The symbol $\coloneqq$ denotes a definition.
For a set $\Omega\subseteq\R^d$, we denote by $\Borel(\Omega)$ its Borel $\sigma$-algebra.
A set $\sA\subseteq\Omega$ is said to be Borel measurable if $\sA\in\Borel(\Omega)$.
Given two measurable spaces $(\sX,\Borel(\sX))$ and $(\sY,\Borel(\sY))$, a function $f:\sX\to \sY$ is Borel measurable if $f^{-1}(\sA)\in\Borel(\sX)$ for every $\sA\in\Borel(\sY)$.
Unless otherwise stated, measurability is understood with respect to the Borel $\sigma$-algebra of the corresponding space.
For a set $\sA\subseteq\Omega$, we denote by $\mathbbm{1}_\sA$ 
its indicator function, i.e., $\mathbbm{1}_\sA(\bv{x})=1$ if $\bv{x}\in \sA$ and zero otherwise.
A random variable is denoted by $\bv{W}$ and its realization is $\bv{w}$. We denote by $p(\mathbf{w})$ the \textit{probability mass function} (pmf) when $\mathbf{W}$ is a discrete random variable, and the \textit{probability density function} (pdf) when $\mathbf{W}$ is continuous.
We denote by $\sD$ the convex set of pdfs on the underlying domain, which is understood from the context.
The expectation of a function $\bv{h}(\cdot)$ with respect to a continuous random variable $\bv{W}$ with density $p(\bv{w})$ is denoted by $\E_{p}[\bv{h}(\bv{w})] \coloneqq \int_{\operatorname{supp} p} \bv{h}(\bv{w})\, p(\bv{w})\, d\bv{w}$, where $\operatorname{supp} p$ denotes the support of $p(\mathbf{w})$.
Whenever we have discrete variables, integrals are replaced with sums.
When clear from the context, we omit the subscript in the integrals.
The joint pdf of $\mathbf{w}_1$ and $\mathbf{w}_2$ is denoted by $p(\mathbf{w}_1,\mathbf{w}_2)$ and the conditional pdf of $\mathbf{w}_1$ with respect to (w.r.t.) $\mathbf{w}_2$ is $p\left( \mathbf{w}_1\mid  \mathbf{w}_2 \right)$.
Given two pdfs $p(\bv{w})$ and $q(\bv{w})$, we say that $p$ is absolutely continuous with respect to $q$, denoted by $p\ll q$, if, for every measurable set $\sA\subseteq\Omega$, $\int_\sA q(\bv{w})d\bv{w} = 0$ implies that ($\implies$) $\int_\sA p(\bv{w})d\bv{w} = 0$.
Equivalently, for densities with respect to the Lebesgue measure, $p(\bv{w})=0$ almost everywhere ({\em a.e.}) on the set where $q(\bv{w})=0$.
We denote by $L^1(\Omega)$ the space of equivalence classes of measurable functions $f{:}\Omega\to\R$ satisfying $\|f\|_{L^1}{\coloneqq}\int_\Omega|f|\,d\mu<\infty$~\cite[Section~6.1]{folland1999real}, where two functions are equivalent if they are equal $\mu$--a.e.;
here, $\mu$ is the Lebesgue measure for continuous variables and the counting measure for discrete variables.
We equip $L^1(\Omega)$ with its norm topology and the corresponding Borel $\sigma$-algebra.
Whenever a different measure $\nu$ is used, we write $L^1(\Omega,\nu)$ for the corresponding space to stress this aspect; the norm is $\|f\|_{L^1(\Omega,\nu)} \coloneqq\int_\Omega |f|\,d\nu$.
Whenever clear from the context, we abbreviate $\|\cdot\|_{L^1(\sX)}$ as $\|\cdot\|_{L^1}$.
For a measurable function $f:\Omega\to\R^d$, we write $f\in L^\infty$ if $\|f\|_{L^\infty}\coloneqq \operatorname*{ess\,sup}_{\bv{w}\in\Omega}\|f(\bv{w})\|_2<\infty$, where the essential supremum is taken with respect to the underlying measure on $\Omega$, and $\|\cdot\|_2$ denotes the Euclidean norm.
For an open set $\Omega\subseteq\R^d$ and $f\in L^1(\Omega)$, the total variation of $f$ is defined by $|Df|(\Omega)\coloneqq
\sup\{\int_\Omega f(\bv{x}) \operatorname{div}\varphi(\bv{x})\,d\bv{x}:
\varphi\in C_c^1(\Omega;\R^d), \|\varphi\|_{L^\infty}\leq1\}$, where $C_c^1(\Omega;\R^d)$ denotes the space of continuously differentiable vector fields with compact support in $\Omega$ {and $\operatorname{div}\varphi(\bv{x})$ denotes the divergence of $\varphi$}.
For $f\in L^1(\Omega)$ and $z\in L^\infty(\Omega)$, we define $\langle f,z\rangle
\coloneqq\int_\Omega fz\,d\mu$ and recall that, by H\"older's inequality,
$\|fz\|_{L^1}\leq\|f\|_{L^1}\|z\|_{L^\infty}$.
The Kullback--Leibler divergence between two pdfs $p(\bv{w})$ and $q(\bv{w})$ is defined as $\DKL{p}{q} \coloneqq \int_{\operatorname{supp} p} p(\bv{w})\ln\left(\frac{p(\bv{w})}{q(\bv{w})}\right)d\bv{w}$ when $p\ll q$, and $\DKL{p}{q}\coloneqq+\infty$ otherwise.
The integral is replaced by a summation when $p(\mathbf{w})$ is a pmf.
The divergence, measuring the discrepancy of the pair $p(\mathbf{w})$, $q(\mathbf{w})$, is nonnegative and $\DKL{p}{q} = 0$ if and only if $p = q$ a.e.
We  also recall the following~\cite{TC_JT:06}.

\begin{lemma}\label{lem:chain_rule}
Let $\bv{W}_1$ and $\bv{W}_2$ be random variables, and $f(\bv{w}_1,\bv{w}_2)$, $g(\bv{w}_1,\bv{w}_2)$ be joint pdfs, and $f(\bv{w}_2\mid\bv{w}_1)$, $g(\bv{w}_2\mid\bv{w}_1)$ be conditional pdfs.
Then: $\DKL{f(\bv{w}_1,\bv{w}_2)}{g(\bv{w}_1,\bv{w}_2)} = \DKL{f(\bv{w}_1)}{g(\bv{w}_1)} 
+ \E_{f(\bv{w}_1)}\left[\DKL{f(\bv{w}_2\mid\bv{w}_1)}{g(\bv{w}_2\mid\bv{w}_1)}\right]$.
\end{lemma}
\hfill\\
The variational free-energy is defined as
\begin{equation}\label{eqn:variational_free_energy}
\mathcal{F}(p(\mathbf{w}),q(\mathbf{w})) \coloneqq \DKL{p(\mathbf{w})}{q(\mathbf{w})} + \E_p\left[l(\mathbf{W})\right],
\end{equation}
where $p(\mathbf{w})$ and $q(\mathbf{w})$ are pdfs, with the latter being a reference distribution often interpreted as generative model, and $l(\cdot)$ is a loss function. The following result is adapted from, e.g.,~\cite{PG_MR_RW:14,ET:09,DG_GR:22},~\cite[Proposition 4.7]{YP-YW:25}.
\begin{lemma}\label{lem:free_energy_optimization}
Given $q(\mathbf{w})\in\sD$, let $l$ be an extended-real-valued Borel measurable function and bounded from below and assume that $0<\int q(\mathbf{w})e^{-l(\mathbf{w})}\,d\mathbf{w}<\infty$.
Consider 
$$
\underset{p(\mathbf{w})\in\sD}{\min} \mathcal{F}(p(\mathbf{w}),q(\mathbf{w})),
$$
with $\mathcal{F}(\cdot,\cdot)$ defined in~\eqref{eqn:variational_free_energy}. Then: (i) the problem is convex; (ii) the unique optimal solution (up to equality a.e.) is  $p^{\ast}(\mathbf{w}) =  \frac{q(\mathbf{w})\exp\left(-l(\bv{w})\right)}{\int q(\mathbf{w})\exp\left(-l(\bv{w})\right)d\bv{w}}$; (iii) the  optimal value is $- \ln\int q(\mathbf{w})\exp\left(-l(\bv{w})\right)d\bv{w}$.
\end{lemma}

\section{Problem statement\label{Sec:problem}}

Let $\bv{X}_k\in\sX\subseteq\R^\dimx$ be the state and $\bv{U}_k\in\sU\subseteq\R^\dimu$ the control input at time-step $k$, {where $\sX$ is open and $\sU$ is Borel measurable}.
The possibly nonlinear and stochastic dynamics of the system is described by the state-transition density $\plant{k}{k-1}$, for which we use the shorthand notation $\shortplant{k}{k-1}$. We also let $\jointxu{k}{k-1} = \plant{k}{k-1}\policy{k}{k-1}$, where $\policy{k}{k-1}$, shortened as $\shortpolicy{k}{k-1}$, is a randomized policy. 
The joint $\jointxu{k}{k-1}$ describes the closed loop dynamics. 
We introduce the density $\refjointxu{k}{k-1} = \refplant{k}{k-1}\refpolicy{k}{k-1}$, which we refer to as generative model. This probabilistic model can encode prior information and/or desired behaviors. In the model: (i) $\refpolicy{k}{k-1}$ is a reference policy capturing a bias intrinsic to the agent; (ii) the transition density $\refplant{k}{k-1}$ is a time-series model  encoding, e.g., prior information or a desired behavior. The transition density is typically inferred from data and may be subject to epistemic uncertainty. Given $\bv{x}_{k-1}\in\sX$, we consider generative models for which the map $(\bv{x}_k,\bv{u}_k)\mapsto \refplant{k}{k-1}$ is Borel measurable.
We let $\shortrefplant{k}{k-1} \coloneqq \refplant{k}{k-1}$ and $\shortrefpolicy{k}{k-1} \coloneqq \refpolicy{k}{k-1}$. We aim to design a policy that minimizes the worst-case variational free-energy under ambiguity in $\refplant{k}{k-1}$. The ambiguity set is constructed around a nominal generative transition density, say $\shortnominalplant{k}{k-1}:=\nominalplant{k}{k-1}$. 
Following standard measurability requirements on transition kernels, see, e.g.,\cite[Chapter~7]{BertsekasShreve1978}, we make:
\begin{assumption}
\label{ass:density_measurability}
The maps $(\bv{x}_{k-1},\bv{u}_k) \mapsto \shortplant{k}{k-1}$ and $(\bv{x}_{k-1},\bv{u}_k) \mapsto \shortnominalplant{k}{k-1}$ from $\sX\times\sU$ into $\sD$ are Borel measurable, with $\sD$ endowed with the $L^1(\sX)$-norm topology.
\end{assumption}
Before introducing the ambiguity set, we let $\widetilde{\sD}(\theta) \coloneqq \left\{q\in\sD:|Dq|(\sX)\leq\theta \right\}$ for some finite $\theta\geq0$.
The total variation bound naturally arises in nonparametric
density estimation based on total variation regularization.

\begin{definition}\label{def:ambiguity_set}
Let $\radius{k}{k-1}$ and $\radiusBV{k}{k-1}$
be finite, nonnegative bounds depending measurably
on $(\bv{x}_{k-1},\bv{u}_k)$, and let
$\shortnominalplant{k}{k-1}\in
\widetilde{\sD}(\radiusBV{k}{k-1})$.
Also, let $0<\delta_0\leq 1\leq\delta_1<\infty$.
The ambiguity set is defined as
\begin{equation*}
\begin{aligned}
\ball{k}{k-1}
\coloneqq\bigl\{&
\shortrefplant{k}{k-1}
\in\widetilde{\sD}(\radiusBV{k}{k-1}):\\
&\DKL{\shortrefplant{k}{k-1}}
{\shortnominalplant{k}{k-1}}
\leq\radius{k}{k-1},\\
&\delta_0\shortnominalplant{k}{k-1}
\leq\shortrefplant{k}{k-1}
\leq\delta_1\shortnominalplant{k}{k-1}
\quad\text{a.e. on }\sX
\bigr\}.
\end{aligned}
\end{equation*}
\end{definition}
\begin{remark}
The total variation bound in Definition~\ref{def:ambiguity_set} is used to establish compactness of the ambiguity set. 
When $\sX$ is finite, the bound  is not needed since the KL-divergence constraint defines a closed subset of the compact probability simplex.
The bounds imposed through $\delta_0$ and $\delta_1$ arise in, e.g.,
risk minimization and robust hypothesis testing, and they imply that the densities have the same support.
\end{remark}

We are now ready to state our control problem:
\begin{problem}\label{prob:main}
Given: (i)  $\mathcal{F}(\cdot,\cdot)$ in~\eqref{eqn:variational_free_energy} with  $l(\bv{x}_{k},\bv{u}_k) \coloneqq \statecost{k} + \actioncost{k}$; (ii) $\shortplant{k}{k-1}$; (iii) $\shortnominalplant{k}{k-1}$ and $\shortrefpolicy{k}{k-1}$; (iv) $\ball{k}{k-1}$. Find $\shortoptimalpolicy{k}{k-1} \coloneqq \optimalpolicy{k}{k-1}$:
\begin{equation}\label{eqn:main_problem}
    \shortoptimalpolicy{k}{k-1} \in \operatorname{arg} \underset{\shortpolicy{k}{k-1} {\in}\sD}{\min} \ \underset{\;\shortrefplant{k}{k-1}{\in}\ball{k}{k-1}}{\max} \mathcal{F} \left(\shortjointxu{k}{k-1},\shortrefjointxu{k}{k-1}\right),
\end{equation}
where: (i) $\shortjointxu{k}{k-1} \coloneqq \jointxu{k}{k-1}$; (ii) $\shortrefjointxu{k}{k-1} \coloneqq\refjointxu{k}{k-1}$.
\end{problem}

In Problem~\ref{prob:main}, the adversary can select a different generative transition density from the corresponding ambiguity set for each control input. We also make the following:
\begin{assumption}\label{ass:pdf_bounds}
Pick $(\bv{x}_{k-1},\bv{u}_k)\in\sX\times\sU$.
Then, $\DKL{\shortplant{k}{k-1}}{\shortnominalplant{k}{k-1}}<\infty$.
\end{assumption}
\begin{remark}
The lower bound imposed through $\delta_0$ in Definition~\ref{def:ambiguity_set}, together with Assumption~\ref{ass:pdf_bounds}, ensures that
$\DKL{\shortplant{k}{k-1}}{\shortrefplant{k}{k-1}}<\infty$ for every $\shortrefplant{k}{k-1}\in\ball{k}{k-1}$.
\end{remark}
\section{Main Results}\label{sec:results}
We first characterize the optimal policy by establishing a weakly dominant strategy for the adversary, which enables tackling Problem~\ref{prob:main} via a bi-level optimization strategy (Section~\ref{sec:Reformulating_mainProb}).
We then reformulate the adversarial problem as concave minimization over likelihood ratios (Section~\ref{sec:tackling_max}).
Finally, we exploit concavity to develop a full-step Frank--Wolfe scheme and establish its convergence and termination guarantees (Section~\ref{sec:Alg}).
Analysis developed for continuous variables; similar arguments apply to the discrete setting.

\subsection{Characterizing the Optimal Policy}\label{sec:Reformulating_mainProb}
By Lemma \ref{lem:chain_rule},  the problem in~\eqref{eqn:main_problem} can be formulated as
\begin{multline}\label{eqn:problem_reformulated}
\underset{\shortpolicy{k}{k-1}\in\sD}{\min} \left\{ \DKL{\shortpolicy{k}{k-1}}{\shortrefpolicy{k}{k-1}} \right. 
+ \E_{\shortjointxu{k}{k-1}}\left[l(\bv{X}_{k},\bv{U}_k)\right] \\
{+}  \underset{\shortrefplant{k}{k-1}\in\ball{k}{k-1}}{\max} \E_{\shortpolicy{k}{k-1}}\left[\DKL{\shortplant{k}{k-1}}{\shortrefplant{k}{k-1}}\right] \bigg\}.
\end{multline}

To address the above maximization, we first establish compactness of
the ambiguity set.
\begin{lemma}
\label{lem:compactness}
For every $(\bv{x}_{k-1},\bv{u}_k)\in\sX\times\sU$, the ambiguity set $\ball{k}{k-1}$ in Definition~\ref{def:ambiguity_set} is convex and compact in $L^1(\sX)$ with respect to its norm topology.
\end{lemma}
\begin{proof}
See Appendix \ref{appendix_lem:compactness}.
\end{proof}
The next result establishes the existence of a measurable maximizer that is independent of the agent's policy.

{\begin{theorem}\label{theo-swap}
Let Assumption~\ref{ass:density_measurability} hold. Pick any $\bv{x}_{k-1}\in\sX$, and let Assumption~\ref{ass:pdf_bounds} hold for every $\bv{u}_k\in\sU$.
Then, there exists a conditional pdf $\optimalshortrefplant{k}{k-1}$ such that  $(\bv{x}_k,\bv{u}_k)\mapsto \optimalshortrefplant{k}{k-1}$ is Borel measurable. Moreover, for every $\bv{u}_k\in\sU$,  $\optimalshortrefplant{k}{k-1}\in\ball{k}{k-1}$ and 
\begin{equation*}
\begin{aligned}
&\DKL{\shortplant{k}{k-1}}
     {\optimalshortrefplant{k}{k-1}}\\
&\qquad =
\max_{\shortrefplant{k}{k-1}\in\ball{k}{k-1}}
\DKL{\shortplant{k}{k-1}}{\shortrefplant{k}{k-1}}.
\end{aligned}
\end{equation*}
Consequently, for every $\shortpolicy{k}{k-1}\in\sD$,
\begin{equation}
\begin{aligned}\label{eq:swapped}
&\underset{\shortrefplant{k}{k-1}\in\ball{k}{k-1}}
{\max}
\E_{\shortpolicy{k}{k-1}}\left[
\DKL{\shortplant{k}{k-1}}{\shortrefplant{k}{k-1}}
\right]\\
&\qquad =\E_{\shortpolicy{k}{k-1}}\left[
\DKL{\shortplant{k}{k-1}}{\optimalshortrefplant{k}{k-1}}
\right]\\
&\qquad =\E_{\shortpolicy{k}{k-1}}\Bigg[
\underset{\shortrefplant{k}{k-1}\in\ball{k}{k-1}}
{\max}
\DKL{\shortplant{k}{k-1}}{\shortrefplant{k}{k-1}}
\Bigg].
\end{aligned}
\end{equation}
\end{theorem}
\begin{proof}
See Appendix~\ref{app:theorema:theo-swap}.
\end{proof}
}
Theorem~\ref{theo-swap} establishes the existence of a weakly dominant strategy for the adversary, see e.g. \cite[Section~6.5]{Hespanha2017}. 
This enables a bi-level solution of Problem~\ref{prob:main}: first computing $\optimalshortrefplant{k}{k-1}$ and then minimizing
\begin{multline}\label{eq:functional_pu}
\mathcal{J}(\shortpolicy{k}{k-1})
\coloneqq \DKL{\shortpolicy{k}{k-1}}{\shortrefpolicy{k}{k-1}} \\
 + \E_{\shortjointxu{k}{k-1}}\left[\statecostexpectation{k} + \actioncostexpectation{k}\right] \\
 +  \E_{\shortpolicy{k}{k-1}}\left[\DKL{\shortplant{k}{k-1}}{\optimalshortrefplant{k}{k-1}}\right].   
\end{multline}

Thus, Problem~\ref{prob:main} becomes a free-energy minimization with a cost augmented by the worst-case transition divergence. The policy can then be computed with the following:
\begin{lemma}\label{lem:optimal_policy}
Let Assumption~\ref{ass:density_measurability} hold. Pick any $\bv{x}_{k-1}\in\sX$, and let Assumption~\ref{ass:pdf_bounds} hold for each $\bv{u}_k\in\sU$. Let $\mathcal{J}(\cdot)$ be given in~\eqref{eq:functional_pu} and assume that: 
\begin{enumerate}
\item[(i)] $\statecost{k}$ and $\actioncost{k}$ are measurable and bounded from below;
\item[(ii)] $\xi (\bv{x}_{k-1},\bv{u}_k) \coloneqq\E_{\shortplant{k}{k-1}}\left[\statecostexpectation{k}\right]+\actioncost{k}$ is finite for a.e. $\bv{u}_k$ with respect to the probability measure induced by $\shortrefpolicy{k}{k-1}$.
\end{enumerate}
Then, the problem
\begin{equation*}
 \underset{\shortpolicy{k}{k-1}\in\sD}{\min} \mathcal{J}(\shortpolicy{k}{k-1}),
\end{equation*}
admits the unique optimal solution\begin{equation}\label{eqn:optimal_policy}
\shortrefpolicy{k}{k-1}\frac{\exp\left(-\xi (\bv{x}_{k-1},\bv{u}_k)-\DKL{\shortplant{k}{k-1}}{\optimalshortrefplant{k}{k-1}}\right)}{Z(\bv{x}_{k-1})},
\end{equation}
and $0<Z(\bv{x}_{k-1})<\infty$ is the normalizer.
\end{lemma}
\begin{proof}  For a given $\bv{x}_{k-1}$, the cost $\mathcal{J}(\cdot)$ in~\eqref{eq:functional_pu} can be written as~\eqref{eqn:variational_free_energy} with $l(\bv{x}_{k-1},\bv{u}_k) =
\xi(\bv{x}_{k-1},\bv{u}_k) +\DKL{\shortplant{k}{k-1}}{\optimalshortrefplant{k}{k-1}}$. The assumptions of Lemma~\ref{lem:free_energy_optimization} are satisfied and this yields the result.
\end{proof}
The existence of a weakly dominant strategy for the adversary, together with the above characterization of the optimal policy, yields the following saddle-point result:
\begin{corollary}\label{cor:GT}
Let the assumptions of Lemma~\ref{lem:optimal_policy} hold and let $\shortoptimalpolicy{k}{k-1}$ and $\optimalshortrefplant{k}{k-1}$ be as in Lemma~\ref{lem:optimal_policy} and Theorem~\ref{theo-swap}, respectively.
Then, the pair $(\shortoptimalpolicy{k}{k-1}, \optimalshortrefplant{k}{k-1})$ is a saddle point of the minimax problem
in~\eqref{eqn:main_problem}.
\end{corollary}
\begin{proof}
From Theorem~\ref{theo-swap}, $\optimalshortrefplant{k}{k-1}$ maximizes the objective in~\eqref{eqn:main_problem} for every admissible policy.
From Lemma~\ref{lem:optimal_policy}, $\shortoptimalpolicy{k}{k-1}$ minimizes the objective for this choice of $\shortrefplant{k}{k-1}$.
Hence, the pair is a saddle point~{\cite[Chapter 4]{BasarOlsder1999}}.
\end{proof}

\subsection{Likelihood-Ratio Reformulation}\label{sec:tackling_max}
We now consider the inner maximization problem 
\begin{equation}\label{eqn:max_DKL}
    \underset{\shortrefplant{k}{k-1}\in\ball{k}{k-1}}{\max}\DKL{\shortplant{k}{k-1}}{\shortrefplant{k}{k-1}},
\end{equation}
which we reformulate as a concave minimization problem over likelihood ratios. Inspired by~\cite{hu2013kullback,Shafiei2025}, to tackle this problem, we introduce a change of variables. We make the following:

\begin{definition}\label{def-ratios}
The likelihood ratio generated by $\shortnominalplant{k}{k-1},\shortrefplant{k}{k-1} \in \ball{k}{k-1}$ is defined as
\begin{equation*}
\ratio{k}{k-1}\coloneqq
\begin{cases}
\dfrac{\shortrefplant{k}{k-1}}
{\shortnominalplant{k}{k-1}},
& \shortnominalplant{k}{k-1}>0,\\
1, & \text{otherwise}.
\end{cases}
\end{equation*}
{The feasible set of likelihood ratios is
$$\sR\coloneqq
\left\{
\ratio{k}{k-1}:
\shortrefplant{k}{k-1}\in\ball{k}{k-1}
\right\}.$$
}
\end{definition}

For each fixed $(\bv{x}_{k-1},\bv{u}_k)$,
we denote by $\mu_k$ the probability measure $d\mu_k(\bv{x}_k)\coloneqq \shortnominalplant{k}{k-1}\,d\bv{x}_k$.
By Definition~\ref{def-ratios}, $\shortrefplant{k}{k-1}=
\ratio{k}{k-1}\shortnominalplant{k}{k-1}$ a.e. on $\sX$.
Hence, $\|\ratio{k}{k-1}\|_{L^1(\sX,\mu_k)}=1$ and $\sR\subseteq L^1(\sX,\mu_k)$.
The convention $0/0=1$ concerns a set of zero $\mu_k$-measure.
By Assumption~\ref{ass:pdf_bounds} and Definition~\ref{def:ambiguity_set}, for every
$\shortrefplant{k}{k-1}\in\ball{k}{k-1}$, we have $\DKL{\shortplant{k}{k-1}}{\shortrefplant{k}{k-1}} = \DKL{\shortplant{k}{k-1}}{\shortnominalplant{k}{k-1}} - \int_{\sX} \shortplant{k}{k-1} \ln\ratio{k}{k-1}\,d\bv{x}_k$.
From Assumption~\ref{ass:pdf_bounds}, both terms on the right-hand side are finite and the first is independent of $\ratio{k}{k-1}$.
Hence, the problem in~\eqref{eqn:max_DKL} is equivalent to:

\begin{problem}\label{problem_main}
Given $\shortplant{k}{k-1}$, $\shortnominalplant{k}{k-1}$, let $\phi_k(\ratio{k}{k-1}) \coloneqq \int_{\sX} \shortplant{k}{k-1}\ln \ratio{k}{k-1} d \bv{x}_k$. Find
\begin{equation}
    \optimalratio{k}{k-1} \in \operatorname{arg} \underset{\ratio{k}{k-1}\in\sR}{\min} \phi_k(\ratio{k}{k-1}).\label{eq:mainproblem}
\end{equation}
\end{problem}
Finding a global minimizer $\optimalratio{k}{k-1}$ of Problem~\ref{problem_main} yields $\optimalshortrefplant{k}{k-1} =
\optimalratio{k}{k-1}\shortnominalplant{k}{k-1}$.
We next establish existence of such a minimizer and characterize the properties of Problem~\ref{problem_main} that we exploit for its algorithmic solution.
\begin{remark}\label{remark:r_limits}
From Definition~\ref{def-ratios} and Definition~\ref{def:ambiguity_set}, every $\ratio{k}{k-1}\in\sR$ satisfies $0<\delta_0
\leq\ratio{k}{k-1} \leq\delta_1<\infty$ a.e. on $\sX$. That is, $\forall r_1,r_2\in\sR$, $\|r_1-r_2\|_{L^\infty(\sX)}\leq\delta_1-\delta_0$. 
\end{remark}

Since the logarithm is concave and $\shortplant{k}{k-1} \geq 0$, then the objective $\phi_k$ is also concave. The next result establishes compactness, convexity and nonemptiness of its feasible set.

\begin{lemma}\label{lemma:C-compact}
The set $\sR$ in Problem \ref{problem_main} is a compact convex nonempty subset of $L^1(\sX,\mu_k)$.
\end{lemma}
\begin{proof}
See Appendix \ref{app:lemma:C-compact}.
\end{proof}

We now establish continuity of $\phi_k$, existence of a global minimizer and a lower bound on $\phi_k$. 

\begin{lemma}
\label{lem:phi_continuity}
Consider Problem~\ref{problem_main} and let Assumption~\ref{ass:pdf_bounds} hold.
Then:

\begin{enumerate}
\renewcommand{\theenumi}{(\roman{enumi})}
\renewcommand{\labelenumi}{\theenumi}
\item \label{lem:phi_continuity-1}
$\phi_k$ is continuous on $\sR$ w.r.t. the $L^1(\sX,\mu_k)$ topology. Problem~\ref{problem_main} admits at least one global minimizer.

\item \label{lem:phi_continuity-2}
For every $\ratio{k}{k-1}\in\sR$, $\phi_k(\ratio{k}{k-1})\geq \ln\delta_0$.
\end{enumerate}
\end{lemma}

\begin{proof}
See Appendix~\ref{app:lem:phi_continuity}.
\end{proof}

To develop a Frank--Wolfe scheme, we next characterize the directional derivative of $\phi_k$ along feasible directions and establish properties needed for the convergence analysis.

\begin{lemma}\label{lem:phi_properties}
Let Assumption~\ref{ass:pdf_bounds} hold.
Then, the objective of Problem~\ref{problem_main} has the following properties:
\begin{enumerate}
\renewcommand{\theenumi}{(\roman{enumi})}
\renewcommand{\labelenumi}{\theenumi}
\item \label{lem:phi_properties-2}
$\forall \ratio{k}{k-1},\sratio{k}{k-1}\in\sR$,
$\phi_k$ is directionally differentiable at $\ratio{k}{k-1}$ along the direction $\sratio{k}{k-1}-\ratio{k}{k-1}$, with
\begin{align}\nonumber
&\lim_{t\downarrow0}
\frac{\phi_k \left(\ratio{k}{k-1} +t(\sratio{k}{k-1}-\ratio{k}{k-1}) \right) -\phi_k(\ratio{k}{k-1})
}{t} \\
&\qquad= \left\langle \frac{\shortplant{k}{k-1}}{\ratio{k}{k-1}},
\sratio{k}{k-1}-\ratio{k}{k-1}
\right\rangle. \label{eq:phi_directional_dev}
\end{align}
Hence, the functional gradient is 
\begin{equation}\label{eq:nabla_phi}
    \nabla\phi_k(\ratio{k}{k-1}) \coloneqq \frac{\shortplant{k}{k-1}}{\ratio{k}{k-1}},
\end{equation}
with $\nabla\phi_k(\ratio{k}{k-1}){\in}L^1(\sX)$ and $\left\| \nabla\phi_k(\ratio{k}{k-1}) \right\|_{L^1} {\leq} \frac{1}{\delta_0}$.
\item \label{lem:phi_properties-3}
Let $\{\ratio{k}{k-1}^n\}_{n\in\N}$ and $\{\sratio{k}{k-1}^n\}_{n\in\N}$ be sequences in $\sR$ converging to some
$\ratio{k}{k-1},\sratio{k}{k-1}\in\sR$, respectively in $L^1(\sX,\mu_k)$.
Then,
\begin{multline}
\left\langle
\nabla\phi_k(\ratio{k}{k-1}^n), \sratio{k}{k-1}^n-\ratio{k}{k-1}^n \right\rangle \\ \label{eq:phi:sequence_convergence}
\longrightarrow
\left\langle
\nabla\phi_k(\ratio{k}{k-1}), \sratio{k}{k-1}-\ratio{k}{k-1} \right\rangle.
\end{multline}
\item \label{lem:phi_properties-4}
For every $\ratio{k}{k-1},\sratio{k}{k-1}\in\sR$,
\begin{multline}
\phi_k(\sratio{k}{k-1}) \leq \phi_k(\ratio{k}{k-1}) + \\ \left\langle \nabla\phi_k(\ratio{k}{k-1}), \sratio{k}{k-1}-\ratio{k}{k-1} \right\rangle. \label{eq:phi:descent}
\end{multline}
\end{enumerate}
\end{lemma}
\begin{proof}
See Appendix \ref{app:lem:phi_properties}.
\end{proof}
\subsection{Algorithm and Convergence Guarantees}\label{sec:Alg}

Building on Lemmas~\ref{lemma:C-compact}
and~\ref{lem:phi_properties}, we adopt a full-step Frank--Wolfe scheme to address Problem~\ref{problem_main}. At each iteration, the algorithm minimizes the linearization of $\phi_k$ around the current iterate over $\sR$. By concavity, the linearization provides an upper bound on the objective. The key steps of the algorithm are summarized as pseudo-code in Algorithm~\ref{alg:svrfi}. At each iteration, Algorithm~\ref{alg:svrfi} computes a search point by solving the linearized subproblem~\eqref{eq_p^n_algo}. The gap in~\eqref{eq_omega} gives the minimum directional derivative over feasible displacements. If the gap is zero, the algorithm terminates; otherwise, a full step is taken
towards the search point. Since the search point belongs to $\sR$, the update in~\eqref{eq:alg_r} preserves feasibility.

\begin{algorithm}
  \caption{Frank--Wolfe algorithm}
  \label{alg:svrfi}
  \begin{algorithmic}[1]
      \STATE {\bf Inputs:} $\shortplant{k}{k-1}$, $\shortnominalplant{k}{k-1}$, {$\sR$}
    \STATE {\bf Initialize:} $n \gets 0$ and choose $\ratio{k}{k-1}^n\in\sR$
        \STATE $\ratioLO{n}{k}{k-1} {\gets} \mathop{\argmin}\limits_{\ratio{k}{k-1}\in\sR} \left\langle \nabla \phi_k(\ratio{k}{k-1}^n),\ratio{k}{k-1}{-}\ratio{k}{k-1}^n\right\rangle$
        \hfill
        \refstepcounter{equation}\label{eq_p^n_algo}
        \textup{(\theequation)}
      \STATE $\gapk(r^n_{k|k-1}) \gets \left\langle \nabla \phi_k(\ratio{k}{k-1}^n),\ratioLO{n}{k}{k-1}-\ratio{k}{k-1}^n\right\rangle$
      \hfill \refstepcounter{equation}\label{eq_omega}
      \textup{(\theequation)}
      \WHILE{$\gapk(r^n_{k|k-1}) \ne 0$}
\STATE Update $\displaystyle\ratio{k}{k-1}^{n+1} \gets \ratioLO{n}{k}{k-1}$
\hfill
\refstepcounter{equation}\label{eq:alg_r}
\textup{(\theequation)}
\STATE Compute $\ratioLO{n+1}{k}{k-1}$ using~\eqref{eq_p^n_algo} with $\ratio{k}{k-1}^{n+1}$
\STATE Compute $\gapk(r^{n+1}_{k|k-1})$ using~\eqref{eq_omega}
\STATE $n \gets n+1$
\ENDWHILE
      \STATE \textbf{return} $\ratio{k}{k-1}^n$
  \end{algorithmic}
\end{algorithm}
Algorithm~\ref{alg:svrfi} starts (line 3) by finding a first search point, $\ratioLO{n}{k}{k-1}$.
This is done by solving the linear problem in~\eqref{eq_p^n_algo} whose objective linearizes $\phi_k$ at $\ratio{k}{k-1}^n$. Since $\sR$ is compact (Lemma~\ref{lemma:C-compact}) and the objective in~\eqref{eq_p^n_algo} is continuous on $\sR$ by Lemma~\ref{lem:phi_properties}\ref{lem:phi_properties-3}, the linear problem admits a solution.
The direction $\ratioLO{n}{k}{k-1}-\ratio{k}{k-1}^n$ is then used (line 4) to quantify the gap, say $\gapk(\ratio{k}{k-1}^n)$, between the current iterate and the solution of~\eqref{eq_p^n_algo}; in Theorem~\ref{thm:FW_convergence}\ref{thm:FW_convergence-1} below we show that $\gapk(\ratio{k}{k-1}^n)$ is finite and nonpositive. The gap is evaluated across lines 5 -- 10. If $\gapk(\ratio{k}{k-1}^n)=0$, the algorithm terminates returning $r^n_{k|k-1}$.
Otherwise, the algorithm proceeds by  generating a new iterate.
By construction, each $\ratioLO{n}{k}{k-1}\in\sR$ so that the update in~\eqref{eq:alg_r} guarantees that $\ratio{k}{k-1}^{n}\in\sR$ at every iteration.

\subsubsection{Well-Posedness and Stationarity}\label{sec:properties} We next establish well-posedness of the linearized subproblems and show that the full-step update yields sufficient descent.
In doing so, we also establish convergence and stationarity guarantees,
together with a convergence rate for the Frank--Wolfe gap.

\begin{theorem}
\label{thm:FW_convergence}
Let Assumption~\ref{ass:pdf_bounds} hold and let $\{\ratio{k}{k-1}^n\}_{n\in\N}$ denote the iterates generated by Algorithm~\ref{alg:svrfi}, initialized with some
$\ratio{k}{k-1}^0\in\sR$. Then:

\begin{enumerate}
\renewcommand{\theenumi}{(\roman{enumi})}
\renewcommand{\labelenumi}{\theenumi}
\item \label{thm:FW_convergence-1}
At every iteration $n\in\N$, the linearized subproblem
in~\eqref{eq_p^n_algo} admits a solution $\ratioLO{n}{k}{k-1}\in\sR$ and the gap $\gapk(\ratio{k}{k-1}^n)$ in~\eqref{eq_omega}
is finite and non-positive.

\item \label{thm:FW_convergence-2}
If $\gapk(\ratio{k}{k-1}^n)=0$, then $\ratio{k}{k-1}^n$ satisfies the first-order stationary condition for Problem~\ref{problem_main}, i.e.,
\begin{equation}\label{eq:stationary_condition}
\!\left\langle
\nabla\phi_k(\ratio{k}{k-1}^n), \ratio{k}{k-1}-\ratio{k}{k-1}^n \right\rangle \geq 0, \;
\forall \ratio{k}{k-1}\in\sR.
\end{equation}
Otherwise, the  update
$\ratio{k}{k-1}^{n+1}
= \ratioLO{n}{k}{k-1}$ satisfies
\begin{equation}\label{eq:descent_alg}
\phi_k(\ratio{k}{k-1}^{n+1})
\leq \phi_k(\ratio{k}{k-1}^{n}) - \left|\gapk(\ratio{k}{k-1}^n)\right|.    
\end{equation}

\item \label{thm:FW_convergence-3}
If the iterate sequence is infinite,
$\{\phi_k(r_{k\mid k-1}^n)\}_{n\in\N}$ is strictly
decreasing and convergent; also, $\gapk(r_{k\mid k-1}^n)\to 0$ as $n\to\infty$.

\item \label{thm:FW_convergence-4}
Every accumulation point of the iterate sequence is a stationary point of
Problem~\ref{problem_main}.
\item \label{thm:FW_convergence-5}
For every $N\geq1$ for which
$\ratio{k}{k-1}^N$ is defined,
\begin{equation}\label{eq:FW_gap_rate}
\min_{0\leq n<N}
\left|\gapk(\ratio{k}{k-1}^n)\right|
\leq
\frac{\phi_k(\ratio{k}{k-1}^0)-\ln\delta_0}{N}.
\end{equation}
\end{enumerate}
\end{theorem}
\begin{proof}
\emph{Item~\ref{thm:FW_convergence-1}:}
pick some $n\in\N$ and consider the linearized objective $\ratio{k}{k-1} \mapsto \left\langle
\nabla\phi_k(\ratio{k}{k-1}^n), \ratio{k}{k-1}-\ratio{k}{k-1}^n \right\rangle$. From Lemma~\ref{lem:phi_properties}\ref{lem:phi_properties-3}, taking the sequence $\{\ratio{k}{k-1}^j\}_{j\in\N}$ to be constant and equal to $\ratio{k}{k-1}^n$,
we get continuity of the linearized objective on $\sR$ with respect to the $L^1(\sX,\mu_k)$ norm. Also, $\sR$ is compact by Lemma~\ref{lemma:C-compact}.
Hence, by the Weierstrass theorem (Theorem~\ref{Theo_Weierstrass}), the  problem in~\eqref{eq_p^n_algo} admits a solution, i.e., $\ratioLO{n}{k}{k-1}\in\sR$.

We now show that $\gapk(\ratio{k}{k-1}^n)$ is finite. From
Lemma~\ref{lem:phi_properties}\ref{lem:phi_properties-2}, $\left\| \nabla\phi_k(\ratio{k}{k-1}^n) \right\|_{L^1(\sX)} \leq \frac{1}{\delta_0}$. Moreover, from Remark~\ref{remark:r_limits} we have that $\left\| \ratioLO{n}{k}{k-1}-\ratio{k}{k-1}^n \right\|_{L^\infty(\sX)}
\leq \delta_1-\delta_0$.
Therefore, by H\"older's inequality,
\begin{align}\nonumber
\left|\gapk(\ratio{k}{k-1}^n)\right| & = \left|  \left\langle \nabla \phi_k(\ratio{k}{k-1}^n),\ratioLO{n}{k}{k-1}-\ratio{k}{k-1}^n\right\rangle \right| \\ \nonumber
& \leq \left\| \nabla \phi_k(\ratio{k}{k-1}^n) \right\|_{L^1} \left\| \ratioLO{n}{k}{k-1}-\ratio{k}{k-1}^n \right\|_{L^\infty} \\
& \leq \frac{\delta_1-\delta_0}{\delta_0} < \infty.
\end{align}
We now show that $\gapk(\ratio{k}{k-1}^n)\leq 0$. Since  $\ratio{k}{k-1}^n\in\sR$ is feasible for the problem in~\eqref{eq_p^n_algo}, by definition of $\ratioLO{n}{k}{k-1}$ we have $\gapk(\ratio{k}{k-1}^n) =   \left\langle \nabla \phi_k(\ratio{k}{k-1}^n),\ratioLO{n}{k}{k-1}-\ratio{k}{k-1}^n\right\rangle \leq \left\langle \nabla \phi_k(\ratio{k}{k-1}^n),\ratio{k}{k-1}^n-\ratio{k}{k-1}^n\right\rangle = 0$.

\emph{Item~\ref{thm:FW_convergence-2}:}
since $\ratioLO{n}{k}{k-1}$ solves~\eqref{eq_p^n_algo},  $\forall \ratio{k}{k-1}\in\sR$, we have
\begin{equation}\label{eq:ineq_gamma}
\gapk(\ratio{k}{k-1}^n) \leq   \left\langle \nabla \phi_k(\ratio{k}{k-1}^n),\ratio{k}{k-1}-\ratio{k}{k-1}^n\right\rangle.
\end{equation}
This shows that~\eqref{eq:stationary_condition} holds when $\gapk(\ratio{k}{k-1}^n)=0$.
Consider now the case where $\gapk(\ratio{k}{k-1}^n)<0$.
By the update rule in~\eqref{eq:alg_r}, $\ratio{k}{k-1}^{n+1}
= \ratioLO{n}{k}{k-1}$.
Applying Lemma~\ref{lem:phi_properties}\ref{lem:phi_properties-4} with $\ratio{k}{k-1}=\ratio{k}{k-1}^n$ and $\sratio{k}{k-1}=\ratioLO{n}{k}{k-1}$, yields
\begin{align}\nonumber
\phi_k(\ratio{k}{k-1}^{n+1}) & = \phi_k(\ratioLO{n}{k}{k-1}) \\ \nonumber
& \leq \phi_k(\ratio{k}{k-1}^n) + \left\langle \nabla\phi_k(\ratio{k}{k-1}^n), \ratioLO{n}{k}{k-1}-\ratio{k}{k-1}^n \right\rangle \\
& =  \phi_k(\ratio{k}{k-1}^n) + \gapk(\ratio{k}{k-1}^n). 
\end{align}
Since $\gapk(\ratio{k}{k-1}^n) < 0$, this shows~\eqref{eq:descent_alg}.

\emph{Item~\ref{thm:FW_convergence-3}:}
assume that $\gapk(\ratio{k}{k-1}^n) \neq 0$ for every $n\in\N$.
Then, by item~\ref{thm:FW_convergence-1}, $\gapk(\ratio{k}{k-1}^n) < 0$ for every $n\in\N$, and item~\ref{thm:FW_convergence-2} gives $\phi_k(\ratio{k}{k-1}^{n+1}) \leq \phi_k(\ratio{k}{k-1}^{n}) - \left|\gapk(\ratio{k}{k-1}^n)\right| < \phi_k(\ratio{k}{k-1}^{n})$.
Hence, the sequence $\{\phi_k(\ratio{k}{k-1}^{n})\}_{n\in\N}$ is monotone decreasing.
Moreover, every iterate generated by
Algorithm~\ref{alg:svrfi} belongs to $\sR$.
Hence, by Lemma~\ref{lem:phi_continuity}~\ref{lem:phi_continuity-2},
$\phi_k(\ratio{k}{k-1}^n)\geq\ln\delta_0$ for every $n\in\N$.
Since $\{\phi_k(\ratio{k}{k-1}^n)\}_{n\in\N}$
is monotone decreasing and it is also bounded from below, the sequence converges, as claimed. We now show that the gap converges to zero. Rearranging~\eqref{eq:descent_alg} gives $0 \leq |\gapk(\ratio{k}{k-1}^n)| \leq \phi_k(\ratio{k}{k-1}^{n}) -  \phi_k(\ratio{k}{k-1}^{n+1})$.
Since the sequence of objective values converges, the difference
between two consecutive terms satisfies $\phi_k(\ratio{k}{k-1}^{n}) -  \phi_k(\ratio{k}{k-1}^{n+1}) \longrightarrow0$.
Hence, $|\gapk(\ratio{k}{k-1}^n)|\longrightarrow 0$ as $n\to\infty$, yielding the desired conclusion.

\emph{Item~\ref{thm:FW_convergence-4}:}
let $\PAccumulation{}{k}{k-1}$ be an accumulation point of $\{\ratio{k}{k-1}^n\}_{n \in \N}$.
Then, there exists a subsequence $\{\ratio{k}{k-1}^{n\ell}\}_{\ell \in \N}$ such that $\ratio{k}{k-1}^{n\ell} \longrightarrow \PAccumulation{}{k}{k-1}$ in $L^1(\sX,\mu_k)$.
Since every iterate belongs to $\sR$ and $\sR$ is compact by Lemma~\ref{lemma:C-compact}, it follows that $\PAccumulation{}{k}{k-1}\in\sR$.
Since the algorithm does not terminate, its stopping criterion
implies that $\gapk(\ratio{k}{k-1}^n)\neq 0$, $\forall n\in\N$.
Therefore, from item~\ref{thm:FW_convergence-3} we have $\gapk(\ratio{k}{k-1}^{n\ell})\longrightarrow 0$ along the subsequence.  We now show that $\PAccumulation{}{k}{k-1}$ satisfies the stationary condition~\eqref{eq:stationary_condition}.
Evaluating~\eqref{eq:ineq_gamma}  along the subsequence $\{\ratio{k}{k-1}^{n\ell}\}_{\ell \in \N}$ yields, for every fixed $\ratio{k}{k-1}\in\sR$,
\begin{equation}\label{eq:ineq_gamma2}
\gapk(\ratio{k}{k-1}^{n\ell}) \leq   \left\langle \nabla \phi_k(\ratio{k}{k-1}^{n\ell}),\ratio{k}{k-1}-\ratio{k}{k-1}^{n\ell}\right\rangle.
\end{equation}
Since $\ratio{k}{k-1}^{n\ell}\longrightarrow
\PAccumulation{}{k}{k-1}$ in $L^1(\sX,\mu_k)$,
applying Lemma~\ref{lem:phi_properties}\ref{lem:phi_properties-3}
to the subsequence $\{\ratio{k}{k-1}^{n\ell}\}_{\ell\in\N}$
and the constant sequence with every term equal to
$\ratio{k}{k-1}$ gives
\begin{multline}\label{eq:ineq_gamma3}
\left\langle \nabla \phi_k(\ratio{k}{k-1}^{n\ell}),\ratio{k}{k-1}-\ratio{k}{k-1}^{n\ell}\right\rangle \\
\longrightarrow \left\langle
\nabla\phi_k(\PAccumulation{}{k}{k-1}),
\ratio{k}{k-1}-\PAccumulation{}{k}{k-1}
\right\rangle.
\end{multline}
Taking the limit as $\ell\to\infty$ in~\eqref{eq:ineq_gamma2} and using the fact that $\gapk(\ratio{k}{k-1}^{n\ell})\longrightarrow 0$ together with~\eqref{eq:ineq_gamma3} yields $0 \leq \left\langle
\nabla\phi_k(\PAccumulation{}{k}{k-1}),
\ratio{k}{k-1}-\PAccumulation{}{k}{k-1}
\right\rangle$.
{Since $\ratio{k}{k-1}\in\sR$ was arbitrarily chosen, the inequality holds for every $\ratio{k}{k-1}\in\sR$.
Thus, $\PAccumulation{}{k}{k-1}$ satisfies the stationary condition~\eqref{eq:stationary_condition}.}

\emph{Item~\ref{thm:FW_convergence-5}:}
Summing~\eqref{eq:descent_alg} over the first $N$ updates yields
$
\sum_{n=0}^{N-1}
\left|\gapk(\ratio{k}{k-1}^n)\right|
\leq
\sum_{n=0}^{N-1}
\bigl[\phi_k(\ratio{k}{k-1}^n)-\phi_k(\ratio{k}{k-1}^{n+1})\bigr]
=
\phi_k(\ratio{k}{k-1}^0)
-\phi_k(\ratio{k}{k-1}^N)
\leq
\phi_k(\ratio{k}{k-1}^0)-\ln\delta_0,
$
where the last inequality follows from Lemma~\ref{lem:phi_continuity}\ref{lem:phi_continuity-2}.
The result follows by dividing both sides by $N$ and observing that the minimum of the $N$ nonnegative terms in the sum does not exceed their average.
\end{proof}

\subsubsection{Strict Local Optimality}\label{sec:strict_local_optimality}
We give a necessary and sufficient condition for a terminal iterate of
Algorithm~\ref{alg:svrfi} to be a strict local minimizer of Problem~\ref{problem_main} when, motivated by mixture-of-experts models for generative transitions~\cite{JordanJacobs1994}, we search among mixtures of pairwise distinct densities $\Polyshortrefplant{k}{k-1}{j}$, $j=1,\ldots,M$, in $\ball{k}{k-1}$. 
Let $\Polyratio{k}{k-1}{j}$ be the likelihood ratio
associated with $\Polyshortrefplant{k}{k-1}{j}$
as in Definition~\ref{def-ratios}. Then, the resulting feasible set for
Problem~\ref{problem_main} is defined as

\begin{definition}\label{def:polytopic_sets}
Let $\Polyshortrefplant{k}{k-1}{j} \in
\ball{k}{k-1}$, $j=1,\ldots,M$.
The polytopic likelihood ratio set, $\sR_{\mathrm{p}}$, is  
\begin{equation*}
    \sR_{\mathrm{p}} \coloneqq \left\{
    \sum_{j=1}^{M}\alpha_j \Polyratio{k}{k-1}{j} :
    \alpha_j\geq0,\,
    \sum_{j=1}^{M}\alpha_j=1
    \right\}.
\end{equation*}
\end{definition}

Since (Lemma~\ref{lemma:C-compact}) $\sR$ is convex, $\sR_{\mathrm{p}}\subseteq\sR$.
Moreover, by definition, $\sR_{\mathrm{p}}$ is a subset of $L^1(\sX,\mu_k)$. We now show that strict local optimality over
$\sR_{\mathrm{p}}$, in the $L^1(\sX,\mu_k)$ topology, can be characterized in terms of uniqueness of the solution to the linearized subproblem~\eqref{eq_p^n_algo} at the terminal iterate.
\begin{theorem}\label{thm:FW_local_minimum_apriori}
Consider Problem~\ref{problem_main} with feasible set $\sR_{\mathrm{p}}$ given in Definition~\ref{def:polytopic_sets}, and let Assumption~\ref{ass:pdf_bounds} hold.
Suppose that Algorithm~\ref{alg:svrfi} terminates at $\ratio{k}{k-1}^n$.
Then $\ratio{k}{k-1}^n$ is a strict local minimizer if and only if
\begin{equation}\label{eq:FW_terminal_unique}
\operatorname*{arg\,min}_{\ratio{k}{k-1}\in\sR_{\mathrm{p}}}
\left\langle\nabla\phi_k(\ratio{k}{k-1}^n),\ratio{k}{k-1}-\ratio{k}{k-1}^n\right\rangle
=\{\ratio{k}{k-1}^n\}.
\end{equation}
\end{theorem}
\begin{proof}
We show the equivalence between the
following statements: (i) $\ratio{k}{k-1}^n$ is a strict local minimizer of Problem~\ref{problem_main} with feasible set $\sR_{\mathrm{p}}$; (ii) the condition in~\eqref{eq:FW_terminal_unique} holds.

\emph{(i) $\Rightarrow$ (ii):}
Assume that $\ratio{k}{k-1}^n$ is a strict local minimizer and that item (ii) does not hold.
Since Algorithm~\ref{alg:svrfi} terminates at $\ratio{k}{k-1}^n$, we have $\gapk(\ratio{k}{k-1}^n)=0$.
Hence, from~\eqref{eq_p^n_algo} and~\eqref{eq_omega}, $\ratio{k}{k-1}^n$ satisfies the stationary condition for Problem~\ref{problem_main} with feasible set $\sR_{\mathrm{p}}$, i.e., $\left\langle
\nabla\phi_k(\ratio{k}{k-1}^n),
\ratio{k}{k-1}-\ratio{k}{k-1}^n
\right\rangle\geq0$, $\forall\ratio{k}{k-1}\in\sR_{\mathrm{p}}$.
Since the above expression is zero at
$\ratio{k}{k-1}=\ratio{k}{k-1}^n$ and item (ii)
does not hold, there exists
$\sratio{k}{k-1}\in\sR_{\mathrm{p}}$,
$\sratio{k}{k-1}\neq\ratio{k}{k-1}^n$, such that $\left\langle
\nabla\phi_k(\ratio{k}{k-1}^n),
\sratio{k}{k-1}-\ratio{k}{k-1}^n
\right\rangle=0$.
Then, by concavity of $\phi_k$, for every $t\in(0,1]$, we have
\begin{multline}\label{eq_concav_minimizer}
\phi_k\bigl(\ratio{k}{k-1}^n+t(\sratio{k}{k-1}-\ratio{k}{k-1}^n)\bigr)
\leq\phi_k(\ratio{k}{k-1}^n) \\ +t\left\langle
\nabla\phi_k(\ratio{k}{k-1}^n),\sratio{k}{k-1}-\ratio{k}{k-1}^n\right\rangle=\phi_k(\ratio{k}{k-1}^n).
\end{multline}
By convexity of $\sR_{\mathrm{p}}$, $\ratio{k}{k-1}^n+
t(\sratio{k}{k-1}-\ratio{k}{k-1}^n) \in\sR_{\mathrm{p}}$ for every $t\in(0,1]$.
Since $\sratio{k}{k-1}\neq\ratio{k}{k-1}^n$,
we have $0<
\big\|t(\sratio{k}{k-1}-\ratio{k}{k-1}^n)\big\|_{L^1(\sX,\mu_k)}
=t\big\|\sratio{k}{k-1}-\ratio{k}{k-1}^n\big\|_{L^1(\sX,\mu_k)}
\to0$ as $t\downarrow0$. Hence, by strict local optimality
of $\ratio{k}{k-1}^n$, for all sufficiently small
$t>0$,
$
\phi_k\bigl(\ratio{k}{k-1}^n+
t(\sratio{k}{k-1}-\ratio{k}{k-1}^n)\bigr)
>\phi_k(\ratio{k}{k-1}^n),
$
contradicting~\eqref{eq_concav_minimizer}.

\emph{(ii) $\Rightarrow$ (i):}
Assume that (ii) holds.
If $\sR_{\mathrm{p}}=\{\ratio{k}{k-1}^n\}$, the conclusion is immediate.
Otherwise, since $\ratio{k}{k-1}^n$ is the unique minimizer in~\eqref{eq:FW_terminal_unique}, it must be a vertex of $\sR_{\mathrm{p}}$.
Without loss of generality, let $\Polyratio{k}{k-1}{1}=\ratio{k}{k-1}^n$. Then,~\eqref{eq:FW_terminal_unique} implies 
\[
\left\langle
\nabla\phi_k(\ratio{k}{k-1}^n),
\Polyratio{k}{k-1}{j}-\ratio{k}{k-1}^n
\right\rangle>0,
\]
for every $j=2,\ldots,M$. By directional differentiability of $\phi_k$
(Lemma~\ref{lem:phi_properties}(i)), for each $j=2,\ldots,M$, the inequality
\begin{equation}\label{eq:local_increase_generators}
\phi_k\bigl(\ratio{k}{k-1}^n+
t(\Polyratio{k}{k-1}{j}-\ratio{k}{k-1}^n)\bigr)
>\phi_k(\ratio{k}{k-1}^n)
\end{equation}
holds for all sufficiently small $t>0$.
Since $M$ is finite, there exists $t_0\in(0,1]$ such that~\eqref{eq:local_increase_generators} holds for every $j=2,\ldots,M$ at $t=t_0$. Now, pick any $\sratio{k}{k-1}$ in the convex hull of $\Polyratio{k}{k-1}{2},\ldots,\Polyratio{k}{k-1}{M}$. That is, 
$\sratio{k}{k-1}=\sum_{j=2}^M \alpha_j\Polyratio{k}{k-1}{j}$, with $\alpha_j\geq0$ and $\sum_{j=2}^M\alpha_j=1$.
Then,
\begin{align}
&\phi_k\bigl(\ratio{k}{k-1}^n+
t_0(\sratio{k}{k-1}-\ratio{k}{k-1}^n)\bigr)
\nonumber\\
&=\phi_k\left(\sum_{j=2}^M\alpha_j
\left[\ratio{k}{k-1}^n+
t_0(\Polyratio{k}{k-1}{j}-\ratio{k}{k-1}^n)\right]
\right)
\nonumber\\
&\geq\sum_{j=2}^M\alpha_j
\phi_k\bigl(\ratio{k}{k-1}^n+
t_0(\Polyratio{k}{k-1}{j}-\ratio{k}{k-1}^n)\bigr)
\nonumber\\
&>\phi_k(\ratio{k}{k-1}^n),
\label{eq:local_increase_hull}
\end{align}
where the first inequality follows from concavity of $\phi_k$ and the second from~\eqref{eq:local_increase_generators} and $\sum_{j=2}^M\alpha_j=1$. Since the convex hull of $\Polyratio{k}{k-1}{2},\ldots,\Polyratio{k}{k-1}{M}$ is compact and does not contain the vertex $\ratio{k}{k-1}^n$, there exists some $\varepsilon>0$ such that
\[
\|\sratio{k}{k-1}-\ratio{k}{k-1}^n\|_{L^1(\sX,\mu_k)}
\geq\varepsilon
\]
for every $\sratio{k}{k-1}$ in this convex hull.
Now, pick any $\ratio{k}{k-1}\in\sR_{\mathrm{p}}$ such that
\[
0<\|\ratio{k}{k-1}-\ratio{k}{k-1}^n\|_{L^1(\sX,\mu_k)}
<t_0\varepsilon.
\]
By Definition~\ref{def:polytopic_sets}, we can write
$\ratio{k}{k-1}=\ratio{k}{k-1}^n+ t(\sratio{k}{k-1}-\ratio{k}{k-1}^n)$ for some $t\in(0,1]$ and some $\sratio{k}{k-1}$ in the convex hull of $\Polyratio{k}{k-1}{2},\ldots,\Polyratio{k}{k-1}{M}$.
Hence,
\begin{align*}
t\varepsilon
&\leq t\|\sratio{k}{k-1}-\ratio{k}{k-1}^n
\|_{L^1(\sX,\mu_k)}\\
&=\|\ratio{k}{k-1}-\ratio{k}{k-1}^n
\|_{L^1(\sX,\mu_k)}
<t_0\varepsilon,
\end{align*}
implying that $t<t_0$.
Since $0<t<t_0$, we can write
\begin{align*}
\ratio{k}{k-1}
&=\ratio{k}{k-1}^n+
t(\sratio{k}{k-1}-\ratio{k}{k-1}^n)\\
&=\left(1-\frac{t}{t_0}\right)\ratio{k}{k-1}^n\\
&\quad+\frac{t}{t_0}
\bigl(\ratio{k}{k-1}^n+
t_0(\sratio{k}{k-1}-\ratio{k}{k-1}^n)\bigr).
\end{align*}
Hence, by concavity of $\phi_k$,
\begin{align*}
\phi_k(\ratio{k}{k-1})
&\geq
\left(1-\frac{t}{t_0}\right)
\phi_k(\ratio{k}{k-1}^n)\\
&\quad+\frac{t}{t_0}
\phi_k\bigl(\ratio{k}{k-1}^n+
t_0(\sratio{k}{k-1}-\ratio{k}{k-1}^n)\bigr)\\
&>\phi_k(\ratio{k}{k-1}^n),
\end{align*}
where the strict inequality follows from~\eqref{eq:local_increase_hull} and $t/t_0>0$.
Thus, $\ratio{k}{k-1}^n$ is a strict local minimizer over $\sR_{\mathrm{p}}$.
\end{proof}
{\subsubsection{Finite Termination}
Given the setting of Section~\ref{sec:strict_local_optimality}, we characterize finite termination of Algorithm~\ref{alg:svrfi} and give a necessary and sufficient condition for it to terminate at a strict local minimizer. We let: (i) $\sV\coloneqq\operatorname{ext}(\sR_{\mathrm{p}})$ be the finite vertex set of $\sR_{\mathrm{p}}$; (ii)  $\operatorname{Adj}(v)$ the vertices adjacent to $v\in\sV$.

\begin{theorem}\label{thm:FW_local_minimum}
Consider Problem~\ref{problem_main} with feasible set $\sR_{\mathrm{p}}$ given in Definition~\ref{def:polytopic_sets} and let Assumption~\ref{ass:pdf_bounds} hold. Assume that: (1) Algorithm~\ref{alg:svrfi} is initialized at some  $v\in\sV$; {(2) the linear optimization~\eqref{eq_p^n_algo} selects a vertex solution}.
Then the algorithm terminates after at most $|\sV|-1$ updates at a stationary vertex. Moreover, the following statements are equivalent:
\begin{enumerate}
\renewcommand{\theenumi}{(\roman{enumi})}
\renewcommand{\labelenumi}{\theenumi}
\item For every initialization at a vertex in $\sV$, Algorithm~\ref{alg:svrfi} terminates at a strict local minimizer of Problem~\ref{problem_main} with feasible set $\sR_{\mathrm{p}}$;
\item For every $v\in\sV$ satisfying $\gapk(v)=0$,
\begin{equation}\label{eq:FW_stationary_vertex_regularity}
\int_{\sX}\shortplant{k}{k-1}
\frac{w-v}{v}\,d\bv{x}_k>0,
\qquad\forall w\in\operatorname{Adj}(v).
\end{equation}
\end{enumerate}
\end{theorem}
\begin{remark}\label{remark_polytope}
Since $\sR_{\mathrm{p}}$ is a compact polytope, the linearized subproblem~\eqref{eq_p^n_algo} always admits a vertex solution. Assumption (2) of Theorem~\ref{thm:FW_local_minimum}  specifies that, in the presence of multiple optimal solutions, Algorithm~\ref{alg:svrfi} selects one that is a vertex.
\end{remark}
\begin{proof}
We first show that Algorithm~\ref{alg:svrfi} terminates at a stationary vertex of $\sR_{\mathrm{p}}$ after at most $|\sV|-1$ updates.
Recall that $\sR_{\mathrm{p}}$ is a nonempty, compact and convex subset of $\sR$.
Hence, the arguments in the proof of items (i) and (ii) of Theorem~\ref{thm:FW_convergence} remain valid when Algorithm~\ref{alg:svrfi} is applied with feasible set $\sR_{\mathrm{p}}$.
Let $\ratio{k}{k-1}^0\in\sV$ be an arbitrary initial vertex. By assumption (2) and Remark~\ref{remark_polytope}, at every iteration $m$, the solution $\tilde{r}_{k|k-1}^m$ selected in~\eqref{eq_p^n_algo} belongs to $\sV$.
Hence, by the update rule in~\eqref{eq:alg_r}, $\ratio{k}{k-1}^{m+1}=\tilde{r}_{k|k-1}^m\in\sV$ whenever an update is performed.
Consequently, all iterates generated by Algorithm~\ref{alg:svrfi} belong to $\sV$.

By Theorem~\ref{thm:FW_convergence}(i), we have $\gapk(\ratio{k}{k-1}^m)\leq0$.
Whenever $\gapk(\ratio{k}{k-1}^m)<0$, it follows from~\eqref{eq:descent_alg} that $\phi_k(\ratio{k}{k-1}^{m+1}) \leq
\phi_k(\ratio{k}{k-1}^m)
-|\gapk(\ratio{k}{k-1}^m)|
< \phi_k(\ratio{k}{k-1}^m)$.
Consequently, iterates associated with distinct iteration indices cannot coincide.
Since $\sV$ is finite and all iterates are distinct,
Algorithm~\ref{alg:svrfi} can perform at most $|\sV|-1$ updates.
Therefore, it terminates at some $\ratio{k}{k-1}^n\in\sV$, with $n\leq|\sV|-1$ and $\gapk(\ratio{k}{k-1}^n)=0$.
By Theorem~\ref{thm:FW_convergence}(ii), $\ratio{k}{k-1}^n$ satisfies
the stationary condition for Problem~\ref{problem_main} with feasible set $\sR_{\mathrm{p}}$.
Next, we show the equivalence between items (i) and (ii).

\underline{(i) $\Rightarrow$ (ii):}
Suppose that item (i) holds and that item (ii) does not hold.
Then, by the negation of~\eqref{eq:FW_stationary_vertex_regularity}
and Lemma~\ref{lem:phi_properties}(i), there exist $v\in\sV$
satisfying $\gapk(v)=0$ and
$w\in\operatorname{Adj}(v)$ such that $\left\langle\nabla\phi_k(v),w-v\right\rangle \leq0$.
On the other hand, since $\gapk(v)=0$,
from~\eqref{eq_p^n_algo} and~\eqref{eq_omega}
we have $\left\langle
\nabla\phi_k(v),\ratio{k}{k-1}-v
\right\rangle\geq0$, $\forall\ratio{k}{k-1}\in\sR_{\mathrm{p}}$.
Since $w\in\sR_{\mathrm{p}}$, the above inequalities yield $\left\langle\nabla\phi_k(v),w-v\right\rangle=0$.

Now, initialize Algorithm~\ref{alg:svrfi} with $\ratio{k}{k-1}^0=v$.
Since $\gapk(\ratio{k}{k-1}^0)=\gapk(v)=0$, the condition of the while loop in Algorithm~\ref{alg:svrfi} is not satisfied.
Hence, the algorithm returns $\ratio{k}{k-1}^0=v$ without performing any update.
Moreover, since $\left\langle\nabla\phi_k(v),w-v\right\rangle
=
\left\langle\nabla\phi_k(v),v-v\right\rangle=0$, and
$\langle\nabla\phi_k(v),\ratio{k}{k-1}-v\rangle
\geq0$ for every $\ratio{k}{k-1}\in\sR_{\mathrm{p}}$,
we have $\{v,w\}\subseteq
\operatorname*{arg\,min}_{\ratio{k}{k-1}
\in\sR_{\mathrm{p}}}
\left\langle
\nabla\phi_k(v),\ratio{k}{k-1}-v
\right\rangle$.
Since $v\neq w$, condition~\eqref{eq:FW_terminal_unique} does not hold.
Therefore, by Theorem~\ref{thm:FW_local_minimum_apriori},
$v$ is not a strict local minimizer of Problem~\ref{problem_main} over $\sR_{\mathrm{p}}$, contradicting item (i).

\underline{(ii) $\Rightarrow$ (i):}
Suppose that item (ii) holds.
If $\sR_{\mathrm{p}}=\{\ratio{k}{k-1}^n\}$, then $\ratio{k}{k-1}^n$ is trivially a strict local minimizer, since there are no other
elements in $\sR_{\mathrm{p}}$. Otherwise, since $\ratio{k}{k-1}^n\in\sV$
and $\gapk(\ratio{k}{k-1}^n)=0$, it follows from~\eqref{eq:FW_stationary_vertex_regularity} and Lemma~\ref{lem:phi_properties}(i) that $\left\langle
\nabla\phi_k(\ratio{k}{k-1}^n),w-\ratio{k}{k-1}^n
\right\rangle =\int_{\sX}\shortplant{k}{k-1}
\frac{w-\ratio{k}{k-1}^n}{\ratio{k}{k-1}^n}
d\bv{x}_k>0$, for every $w\in\operatorname{Adj}(\ratio{k}{k-1}^n)$.

Recall that $\sR_{\mathrm{p}}$ is a polytope generated by finitely many likelihood ratios (Definition~\ref{def:polytopic_sets}) and hence its affine hull is finite-dimensional. Therefore, its affine hull can be identified with a finite-dimensional Euclidean space.
Since a polytope is contained in the tangent cone at any of its vertices
(see~\cite[Section 2, Eqs.~(3)--(4)]{GuptePoznanovic2018}),
for every $\ratio{k}{k-1}\in \sR_{\mathrm{p}}\setminus\{\ratio{k}{k-1}^n\}$, the difference $\ratio{k}{k-1}-\ratio{k}{k-1}^n$ can be expressed as a conic combination of the directions associated with the adjacent vertices, i.e., there exist nonnegative coefficients
$\lambda_w$, not all zero, such that $\ratio{k}{k-1}-\ratio{k}{k-1}^n =\sum_{w\in\operatorname{Adj}(\ratio{k}{k-1}^n)}
\lambda_w(w-\ratio{k}{k-1}^n)$.
Hence, by linearity of $\langle\nabla\phi_k(\ratio{k}{k-1}^n),\cdot\rangle$, we obtain $\left\langle
\nabla\phi_k(\ratio{k}{k-1}^n),
\ratio{k}{k-1}-\ratio{k}{k-1}^n
\right\rangle=
\sum_{w\in\operatorname{Adj}(\ratio{k}{k-1}^n)}
\lambda_w
\left\langle
\nabla\phi_k(\ratio{k}{k-1}^n),
w-\ratio{k}{k-1}^n
\right\rangle>0$, where the strict inequality follows from
$\lambda_w\geq0$, with at least one $\lambda_w>0$,
and~\eqref{eq:FW_stationary_vertex_regularity}.
Since $\ratio{k}{k-1}$ was arbitrarily chosen in
$\sR_{\mathrm{p}}\setminus\{\ratio{k}{k-1}^n\}$
and
$\langle\nabla\phi_k(\ratio{k}{k-1}^n),
\ratio{k}{k-1}^n-\ratio{k}{k-1}^n\rangle=0$,
we have $\operatorname*{arg\,min}_{\ratio{k}{k-1}
\in\sR_{\mathrm{p}}}
\left\langle
\nabla\phi_k(\ratio{k}{k-1}^n),
\ratio{k}{k-1}-\ratio{k}{k-1}^n
\right\rangle
=\{\ratio{k}{k-1}^n\}$.
Thus, condition~\eqref{eq:FW_terminal_unique} in Theorem~\ref{thm:FW_local_minimum_apriori} is satisfied.
Therefore, $\ratio{k}{k-1}^n$ is a strict local minimizer of Problem~\ref{problem_main} over $\sR_{\mathrm{p}}$.
Since the initial vertex was arbitrarily chosen in $\sV$, item (i) holds.
Therefore, (i) and (ii) are equivalent.
\end{proof}}

\section{Experiments Results}\label{Sec:experiments}
\begin{figure}[tb!]
    \centering
    \includegraphics[width=\columnwidth]{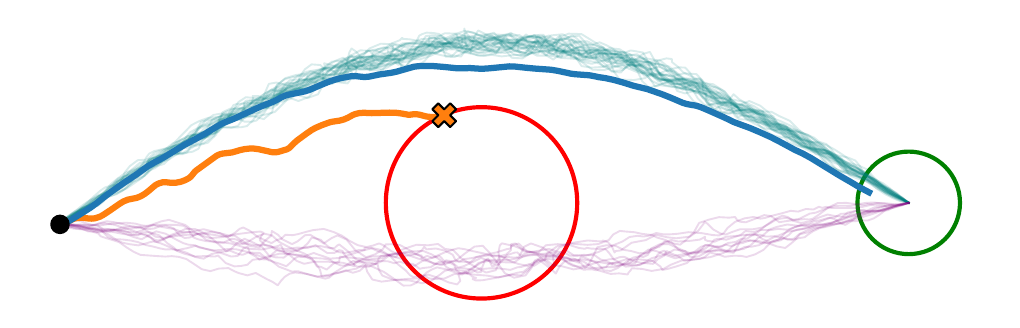}
    \caption{Task: reaching the goal  (green circle) from initial position (black dot) while avoiding a hazardous area (red circle). Thin trajectories are uncontaminated (teal) and contaminated (purple) demonstrations. Thick lines show the behavior of the robot with {$30\%$ of contaminated demonstrations} using: (i) robust policy (blue); (ii) nominal policy (orange). 
    }
    \label{fig:trajectory_example}
\end{figure}

We illustrate the effectiveness of our results on a rover navigation task in which the robot policy is synthesized from demonstrations. The task consists in navigating from an initial position to a goal position while avoiding a hazardous area (Fig.~\ref{fig:trajectory_example}). The demonstrations are encoded in a nominal generative model that is learned from a demonstration dataset. Data are initially collected from example trajectories that successfully drive the robot to the goal. Across the experiments, the dataset is  progressively contaminated with demonstrations that pass through the hazardous area. Following classical contamination models, the contamination may represent adversarial/malicious data and/or low quality (e.g., hazard-unaware) demonstrations~\cite{YW-BD-CX:23}. Results are validated via the Robotarium simulator~\cite{SW-PG-LW-SM-GN-MM-ME:20}. Throughout the experiments we compare the results of our approach with the results of a policy obtained by setting $\eta = 0$. In this case, $\ball{k}{k-1}=\{\shortnominalplant{k}{k-1}\}$ and the policy, simply termed as {nominal}, reduces to the one in~\cite{EG_HJ_CDV_GR:25}. Further details on the implementation, together with the code to reproduce the results, are available in~\cite{FR:26_github}.

\subsubsection*{Setup} The robot state is the pose $\bv{x}_k=[p_{x,k},p_{y,k},\theta_k]^\top\in [-1.6,1.6]\times[-1,1]\times[-\pi,\pi)$\footnote{The boundary has Lebesgue measure zero. Hence, for the purposes of applying our results, we can identify the state space with its interior.}, where the first two components denote the planar position $\bv{p}_k$ within the Robotarium workspace, and $\theta_k$ is the orientation. The robot follows a standard nonlinear discrete-time unicycle dynamics with input $\bv{u}_k=[v_k,\omega_k]^\top {\in [-0.2, 0.2]}\times[-3.6, 3.6]$ and integration step $\Delta t=0.165\,\mathrm{s}$. The transition density $\shortplant{k}{k-1}$ is modeled using Gaussian distributions for the planar position and wrapped Gaussian distributions for the orientation, centered at the predictions of the nonlinear unicycle dynamics; see~\cite{FR:26_github} for parameters.
Thus, $\shortplant{k}{k-1}$ is the (wrapped) Gaussian transition density centered at the unicycle dynamics. The goal is a circle centered in $\bv{p}_{\mathrm g}=[1.25,0]^\top$ with radius $0.15\,\mathrm{m}$ (Fig.~\ref{fig:trajectory_example}).  The hazardous area is a circle of radius $0.28\,\mathrm{m}$ centered at the origin of the workspace.  The state cost $\statecost{k}=10\|\bv{p}_k-\bv{p}_{\mathrm g}\|_2^2$ penalizes the distance from the goal, while the action cost $\actioncost{k}$ is zero. Hence, the costs do not account for the presence of the hazardous area. The reference policy $\shortrefpolicy{k}{k-1}$ is uniform, while the nominal generative model $\shortnominalplant{k}{k-1}$ is learned from $N_{\mathrm d}=40$ demonstrations via Gaussian kernel density estimation~\cite{KVM-PEJ:09}. The transition model and the Gaussian kernel density estimate (both restricted to $\sX$ and normalized accordingly) satisfy Assumption~\ref{ass:density_measurability} and Assumption~\ref{ass:pdf_bounds}.
Each demonstration is a trajectory between the initial position $\bv{p}_0$ and the goal:  uncontaminated demonstrations are trajectories that avoid the hazard, while the contaminating demonstrations pass through the hazardous area; see Fig.~\ref{fig:trajectory_example} and~\cite{FR:26_github} for details. 

\subsubsection*{Computing the policy} In our implementation, we discretize the state and action spaces. Since the resulting state
space is finite, the total variation bound in Definition~\ref{def:ambiguity_set} is not needed for compactness.
Also, since the nominal pmf is strictly positive and the state space is finite, the likelihood ratios are bounded from above. By imposing a strictly positive lower bound on the feasible likelihood ratios in the linear problem tackled within Algorithm~\ref{alg:svrfi}, we ensure that the bounds in Definition~\ref{def:ambiguity_set} are satisfied. At each time-step, the actions applied to the robot are sampled from the policy in~\eqref{eqn:optimal_policy}, with $\optimalshortrefplant{k}{k-1}$ set to $\shortnominalplant{k}{k-1}\ratio{k}{k-1}^n$, where $\ratio{k}{k-1}^n$ is the output of Algorithm~\ref{alg:svrfi}.
The algorithm takes as input $\shortplant{k}{k-1}$ and $\shortnominalplant{k}{k-1}$  together with the ambiguity radius, $\eta$.
The radius is computed from the available demonstration dataset via bootstrap resampling~\cite{JG-MJK-AEBL:21}.
We run Algorithm~\ref{alg:svrfi} from multiple feasible initializations, retaining the solution with the lowest objective value.
Additionally, for a subset of optimization instances, we compare this value with those of alternative feasible candidates.

\subsubsection*{Results} We consider contamination levels from $0\%$ to $45\%$ in increments of $5\%$, progressively replacing in the example dataset uncontaminated demonstrations with contaminating trajectories. For each contamination level, we perform $40$ experiments and compare the behavior of the robot when our policy is used with the behavior of the robot when the nominal policy is used.
In each experiment, both policies are evaluated using the same initial conditions and demonstration data. 
An episode/experiment terminates when the robot remains within the goal region for one $\Delta t$, enters the hazardous area or exits the workspace. The task is successful if the robot reaches the goal avoiding the hazard.
\begin{figure*}[tb!]
\centering
\begin{minipage}{0.329\textwidth}
\centering
\includegraphics[width=\linewidth]{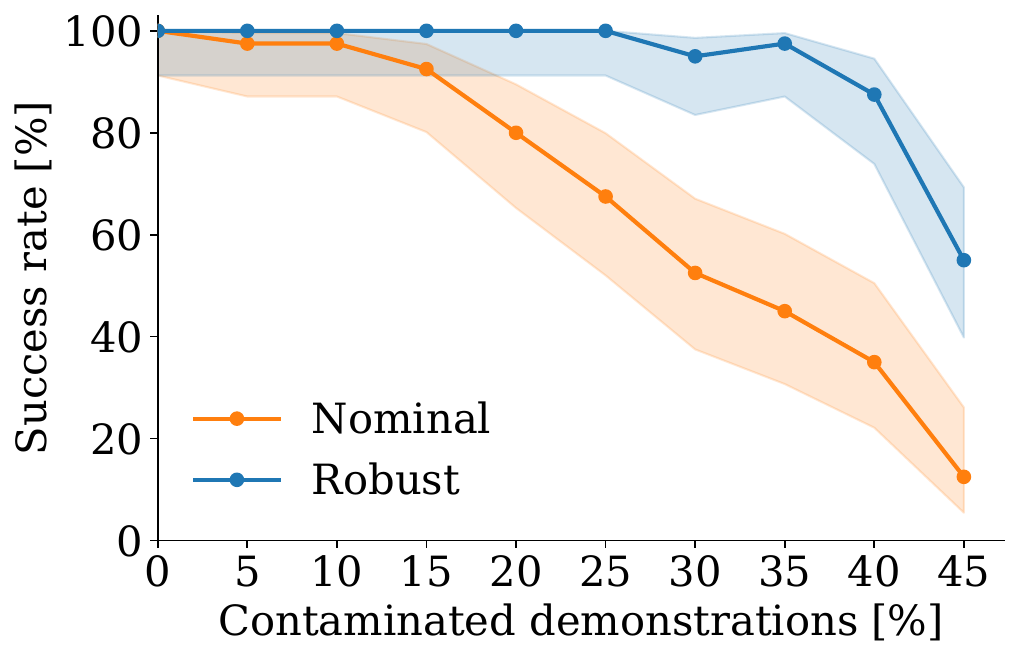}\\[-1mm]
{\small (a)}
\end{minipage}\hfill
\begin{minipage}{0.329\textwidth}
\centering
\includegraphics[width=\linewidth]{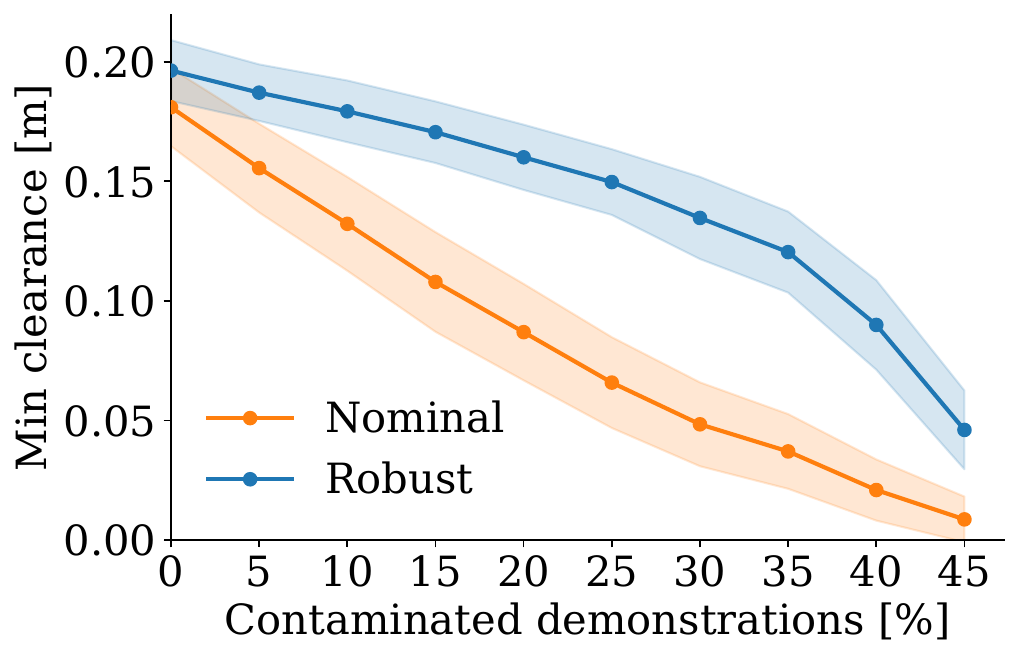}\\[-1mm]
{\small (b)}
\end{minipage}\hfill
\begin{minipage}{0.329\textwidth}
\centering
\includegraphics[width=\linewidth]{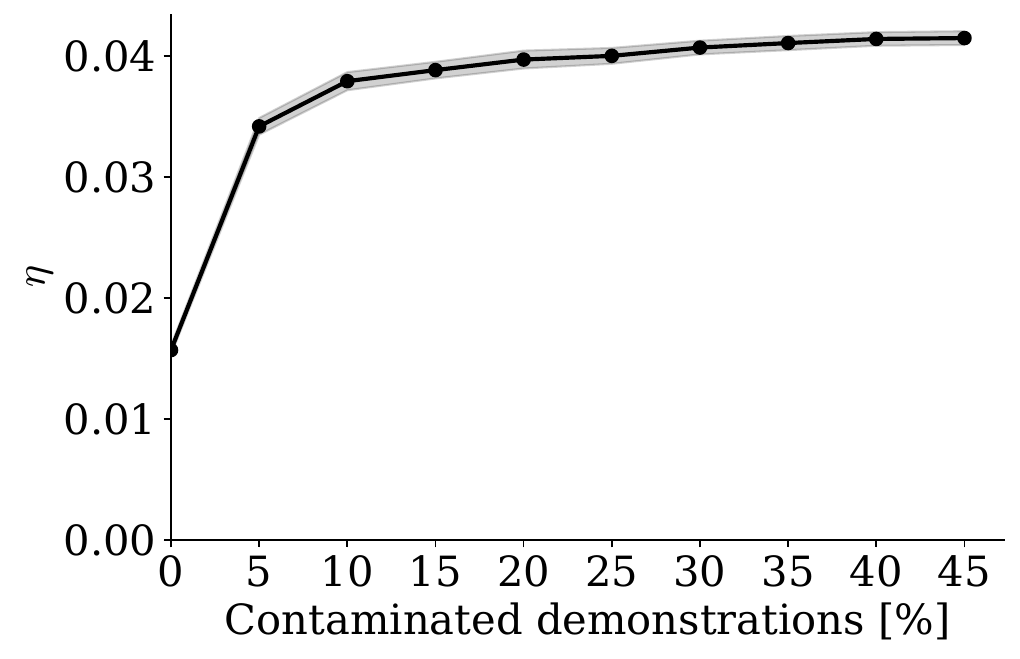}\\[-1mm]
{\small (c)}
\end{minipage}
\caption{Experiments results for the robust (this paper) and nominal policy. The number of experiments for each contamination level is $40$. Panel a: success rates. Panel b: minimum clearance from the hazard across experiments. Larger values indicate greater separation from the hidden hazard. Panel c: ambiguity radius $\eta$ from the bootstrap. In all panels thick lines denote averages, while shaded regions denote $95\%$ confidence intervals computed using: (i) Wilson intervals for panel a; (ii)  $\pm1.96$ standard errors for panels b--c.}
\label{fig:numerical_results}
\end{figure*}
Fig.~\ref{fig:trajectory_example} illustrates the results of one experiment with $30\%$ of contaminated demonstrations. The robust policy enables the robot to complete the task, while the nominal policy enters the hazardous area. The performance of both policies is further assessed in Fig.~\ref{fig:numerical_results}, where we report the success rate and minimum clearance from the hazard across contamination levels, together with the ambiguity radius $\eta$ estimated via bootstrap.
The robust policy achieves a $100\%$ success rate up to $25\%$ contamination and, at $35\%$ contamination, it achieves a success rate of $97.5\%$, compared with $45\%$ for the nominal policy (panel a).
Moreover, the robust policy maintains greater clearance from the hazard across all contamination levels (panel b), while the ambiguity radius increases with contamination (panel c).
Overall, the robust policy consistently outperforms the nominal policy.

\section{Conclusion \label{sec:conclusion}}
We considered the problem of synthesizing free-energy-minimizing policies under generative model ambiguity for nonlinear, non-stationary stochastic systems with possibly nonconvex costs.
We formulated this problem as a distributionally robust decision-making problem and established a weakly dominant strategy for the adversary, enabling a bi-level optimization approach.
We proved {saddle-point} existence and showed that the unique optimal policy retains the exponential form of nominal free-energy policies.
Policy computation requires solving an infinite-dimensional concave minimization problem over likelihood ratios, for which we established existence of a global minimizer.
Exploiting concavity, we adopted a full-step Frank--Wolfe scheme and established stationarity guarantees with an $\mathcal{O}(1/N)$ best-iterate rate for the Frank--Wolfe gap. For polytopic ambiguity sets, we characterized strict local optimality of terminal iterates, established finite termination, and derived necessary and sufficient conditions for termination at strict local minimizers.
The effectiveness of the results was illustrated via simulations. From a theoretical perspective, future research may focus on extending the framework to Wasserstein ambiguity sets, incorporating ambiguity in the reference policy, and addressing partially observable settings. From an application-oriented perspective we aim to exploit Monte Carlo sampling to obtain probabilistic certificates of global suboptimality for terminal iterates of Algorithm~\ref{alg:svrfi}, without discretizing the state space. Indeed, starting from concavity of $\phi_k$ and Definition~\ref{def:polytopic_sets}, a probabilistic certificate may be obtained by exploiting the bounds in Remark~\ref{remark:r_limits}, Hoeffding's inequality and the union bound.

\subsubsection*{Acknowledgments}
We acknowledge the use of ChatGPT–5.6 for assistance with improving wording/grammar. All outputs were carefully reviewed and verified by the authors.

\appendices
\section{Proofs and Instrumental Results}
For a set-valued map $G:\Omega\rightrightarrows \sY$, we define $\operatorname{graph}(G)\coloneqq\{(\omega,y)\in\Omega\times \sY:y\in G(\omega)\}$.
For measurable spaces $(\Omega,\sA)$ and
$(\sY,\mathcal B)$, $\sA\otimes\mathcal B$ is their product $\sigma$-algebra. 
Given a set $\sE\subseteq\Omega\times\sY$, $\operatorname{proj}_{\Omega}(\sE) \coloneqq \{\omega\in\Omega:\exists y\in\sY,\, (\omega,y)\in\sE\}$ is its projection onto $\Omega$.
The following results are adapted from~\cite[Corollary~2.35]{Aliprantis2006} and~\cite[Theorem 18.18]{Kechris1995}, respectively. 

\begin{theorem}[{Weierstrass}]
\label{Theo_Weierstrass}
Let $\Omega$ be a nonempty compact topological space and let $f : \Omega \to \R$ be continuous.
Then $f$ attains both its maximum and its minimum on $\Omega$.
\end{theorem}

\begin{theorem}[Borel projection and measurable selection]
\label{Theo_Berge-Aumann}
Let $\Omega$ be a Borel subset of a Polish space, endowed with its Borel $\sigma$-algebra, and let $\sY$ be a Polish space.
Let $G:\Omega\rightrightarrows \sY$ be a set-valued map with compact, possibly empty, values such that $\operatorname{graph}(G) \in\Borel(\Omega)\otimes\Borel(\sY)$. 
Then, the following hold: (i) the projection $\operatorname{proj}_{\Omega}(\operatorname{graph}(G))$ is a Borel subset of $\Omega$; (ii) there exists a Borel measurable selector  $s:\operatorname{proj}_{\Omega} (\operatorname{graph}(G))\to \sY$ such that $s(\omega)\in G(\omega)$ for every
$\omega\in\operatorname{proj}_{\Omega}
(\operatorname{graph}(G))$.
In particular, if $G(\omega)$ is nonempty for every $\omega\in\Omega$, then the selector is defined on the whole of $\Omega$.
\end{theorem}
We also give the following:
\begin{lemma}\label{lemma:aux:appendix}
Let $(\Omega,\sA)$ be a measurable space, and let $\mu$ and $\nu$ be finite measures on this space ($\mu,\nu<\infty$) such that $\nu\ll\mu$.
Let $\{f_n\}_{n\in\N}$ and $f$ be measurable functions satisfying: 
\begin{enumerate}
    \item[(i)] $\|f_n-f\|_{L^1(\Omega,\mu)}\longrightarrow0$;
    \item[(ii)] for some $K<\infty$, $|f_n-f|\le K$, $\mu$--a.e., $\forall n\in\N$.
\end{enumerate}
Then, $\|f_n-f\|_{L^1(\Omega,\nu)}\longrightarrow0$.
\end{lemma}
\begin{proof}
Since $\mu$ and $\nu$ are finite  and $\nu\ll\mu$, by the Radon–Nikodym Theorem~\cite[Section 13.6]{Aliprantis2006} there exists a nonnegative measurable function $w\coloneqq d\nu/d\mu$. Since $\nu$ is finite, $\int_\Omega w\,d\mu=\nu(\Omega)<\infty$ and hence $w\in L^1(\Omega,\mu)$.

Pick any  $\alpha>0$. Then, from (ii) we have $\|f_n-f\|_{L^1(\Omega,\nu)} = \int_\Omega |f_n-f|\,d\nu= \int_\Omega w|f_n-f|\,d\mu =\int_{\{w\leq\alpha\}}w|f_n-f|d\mu +\int_{\{w>\alpha\}}w|f_n-f|d\mu \le \alpha\|f_n-f\|_{L^1(\Omega,\mu)} + K\int_{\{w>\alpha\}}w d\mu$. Note that $w\in L^1(\Omega,\mu)$ and $0\leq w\mathbbm{1}_{\{w>\alpha\}}\leq w$, with $w\mathbbm{1}_{\{w>\alpha\}}\to 0$ $\mu$-a.e. as $\alpha\to\infty$. Hence, the Dominated Convergence Theorem~\cite[Theorem~2.24]{folland1999real} implies that $\int_{\{w>\alpha\}}w\,d\mu\longrightarrow0$. Given an arbitrary $\varepsilon>0$, first pick $\alpha>0$ such that $K\int_{\{w>\alpha\}}w\,d\mu<\varepsilon/2$.
For this fixed $\alpha$, from (i)  we have that $\alpha\|f_n-f\|_{L^1(\Omega,\mu)}<\varepsilon/2$ for all sufficiently large $n$.
Hence, $\|f_n-f\|_{L^1(\Omega,\nu)}<\varepsilon$ for all sufficiently large $n$.
Since $\varepsilon>0$ is arbitrary, the desired convergence follows.
\end{proof}

\subsection{Proof of Lemma~\ref{lem:compactness}\label{appendix_lem:compactness}}
Fix $(\bv{x}_{k-1},\bv{u}_k)\in\sX\times\sU$.
We first show that $\ball{k}{k-1}$ is convex.
Indeed, $\sD$ is convex, the total variation $|Dq|(\sX)$ is convex (being the supremum of linear functionals), the KL divergence is convex in its first argument, and the bounds imposed through $\delta_0$ and $\delta_1$ are affine inequalities in $\shortrefplant{k}{k-1}$.
Hence, by Definition~\ref{def:ambiguity_set}, $\ball{k}{k-1}$ is convex.
Then, we establish compactness. First (Step 1), we prove that $\ball{k}{k-1}$ in Definition~\ref{def:ambiguity_set} is relatively compact in $L^1(\sX)$, i.e., its closure is compact.
In step 2 we show that the set is closed.
Since a closed set coincides with its closure, compactness follows from the fact that a closed subset of a compact space is compact.

\noindent{\bf{Step 1.}}
We establish relative compactness of $\ball{k}{k-1}$ by showing that every sequence in the ambiguity set admits a Cauchy subsequence in $L^1(\mathcal X)$.
Since $L^1(\mathcal X)$ is complete, this implies that the closure of the ambiguity set is compact (see~\cite[Theorem 0.25]{folland1999real}).
Let $\{q_n\}_{n\in\N}\subseteq\ball{k}{k-1}$.
Since $\sX$ is open, we can take $\{\sA_j\}_{j\in\N}$ as an increasing sequence ($\sA_j\subseteq\sA_{j+1}$) of relatively compact open subsets of $\sX$ such that $\bigcup_{j\in\N}\sA_j=\sX$.
By Definition~\ref{def:ambiguity_set}, $q_n\leq\delta_1\shortnominalplant{k}{k-1}$ a.e. on $\sX$ for every $n\in\N$.
Hence,
\begin{equation}\label{eq_conv_an}
\begin{aligned}
&\sup_{n\in\N}
\int_{\sX\setminus\sA_j}q_n\,d\bv{x}_k \leq
\delta_1\int_{\sX\setminus\sA_j}
\shortnominalplant{k}{k-1}\,d\bv{x}_k
\longrightarrow0
\end{aligned}
\end{equation}
as $j\to\infty$, since $\shortnominalplant{k}{k-1}\in L^1(\sX)$ and $\sX\setminus\sA_j\downarrow\emptyset$.
Also, by Definition~\ref{def:ambiguity_set}, $\|q_n\|_{L^1(\sX)}=1$ and
$|Dq_n|(\sX)\leq\radiusBV{k}{k-1}<\infty$, for all $n\in\N$.
Hence, for every $j\in\N$,
\begin{equation*}
\sup_{n\in\N}\left(
\|q_n\|_{L^1(\sA_j)}+|Dq_n|(\sA_j)
\right)
\leq 1+\radiusBV{k}{k-1}<\infty.
\end{equation*}
By the local compactness theorem for functions of bounded variation~\cite[Theorem~3.23]{ambrosio2000functions}, there exists a subsequence, still denoted by $\{q_n\}$, that converges in $L^1(\sA_j)$ for every $j\in\N$. We now combine the convergence in $L^1(\sA_j)$ with \eqref{eq_conv_an} to show that $\{q_n\}$ is Cauchy in $L^1(\sX)$.
Pick some $\varepsilon>0$, we can choose $j$ sufficiently large such that $\sup_{n\in\N}\int_{\sX\setminus\sA_j}q_n d\bv{x}_k<\frac{\varepsilon}{3}$.
For this fixed $j$, since the selected subsequence converges in $L^1(\sA_j)$, there exists $N\in\N$ such that $\|q_n-q_m\|_{L^1(\sA_j)}<\varepsilon/3$ for all $n,m\geq N$. Then, by the triangle inequality, $\|q_n-q_m\|_{L^1(\sX)} \leq\|q_n-q_m\|_{L^1(\sA_j)}+\int_{\sX\setminus\sA_j}q_n d\bv{x}_k
+\int_{\sX\setminus\sA_j}q_m d\bv{x}_k <\varepsilon$, for all $n,m\geq N$.
Therefore, the selected subsequence is Cauchy in $L^1(\sX)$. Since $L^1(\sX)$ is complete, the selected Cauchy subsequence converges in $L^1(\sX)$.
As the original sequence was arbitrarily chosen in $\ball{k}{k-1}$, this proves that the ambiguity set is relatively compact in $L^1(\sX)$.

\noindent{\bf{Step 2.}} We now prove that $\ball{k}{k-1}$ is closed in
$L^1(\sX)$.
Pick any sequence $\{q_n\}_{n\in\N}\subseteq\ball{k}{k-1}$ converging to $q$ in $L^1(\sX)$.
We show that $q\in\ball{k}{k-1}$. Since the set of probability densities on $\sX$ is closed in $L^1(\sX)$, $q$ is also a probability
density on $\sX$. Moreover, recall (Section \ref{sec:notation}) that  $|D q|(\sX)$ is defined on $L^1(\sX)$; the total variation  is  also lower semicontinuous w.r.t. $L^1(\sX)$ convergence, see~\cite[Remark~3.5 and Proposition~3.6]{ambrosio2000functions}.
Hence,
\begin{equation*}
|D q|(\sX)
\leq\liminf_{n\to\infty}|Dq_n|(\sX)
\leq\radiusBV{k}{k-1}<\infty.
\end{equation*}
Finally, since $q_n\to q$ in $L^1(\sX)$, the corresponding probability measures converge weakly. Hence, by the lower semicontinuity of the KL divergence w.r.t. weak convergence of probability measures, see~\cite[Lemma~1.4.3(b)]{DupuisEllis1997}, 
$\DKL{q}{\shortnominalplant{k}{k-1}}
\leq\liminf_{n\to\infty}
\DKL{q_n}{\shortnominalplant{k}{k-1}}
\leq\radius{k}{k-1}$.
Moreover, since $q_n\to q$ in $L^1(\sX)$, there exists a subsequence $\{q_{n_\ell}\}_{\ell\in\N}$ converging to $q$ a.e. on $\sX$.
By Definition~\ref{def:ambiguity_set}, for every
$\ell\in\N$, $\delta_0\shortnominalplant{k}{k-1}
\leq q_{n_\ell}
\leq\delta_1\shortnominalplant{k}{k-1}$, a.e. on $\sX$.
Taking the limit as $\ell\to\infty$ in the above inequalities and using the a.e. convergence of $q_{n_\ell}$ to $q$, we obtain $\delta_0\shortnominalplant{k}{k-1}
\leq q
\leq\delta_1\shortnominalplant{k}{k-1}$  a.e. on $\sX$.
Therefore, $q\in\ball{k}{k-1}$.
Since the convergent sequence $\{q_n\}_{n\in\N}$ was arbitrarily chosen in $\ball{k}{k-1}$ and $L^1(\sX)$ is a metric space, $\ball{k}{k-1}$ is closed in $L^1(\sX)$.
This, together with Step 1 shows that the ambiguity set is compact in $L^1(\sX)$.
\hfill$\blacksquare$
{\begin{remark}
Lemma~\ref{lem:compactness} also holds if the bounds involving $\delta_0$ and $\delta_1$ are omitted from Definition~\ref{def:ambiguity_set}.
Indeed, let $a_{n,j}\coloneqq \int_{\sX\setminus\sA_j}q_n\,d\bv{x}_k$
and $b_j\coloneqq \int_{\sX\setminus\sA_j} \shortnominalplant{k}{k-1}\,d\bv{x}_k$.
Since $\sA_j\uparrow\sX$ and $\shortnominalplant{k}{k-1}\in L^1(\sX)$,
we have $b_j\to0$ as $j\to\infty$.
For $0<b_j<1$, the log-sum inequality yields
$
\radius{k}{k-1}
\geq
\DKL{q_n}{\shortnominalplant{k}{k-1}}
\geq
a_{n,j}\ln\frac{a_{n,j}}{b_j} +(1-a_{n,j})
\ln\frac{1-a_{n,j}}{1-b_j}
\geq
a_{n,j}\ln\frac{1}{b_j}-\ln 2,
$
where the last inequality follows from $a\ln a+(1-a)\ln(1-a)\geq-\ln2$ for $a\in[0,1]$.
Consequently,
$
\sup_{n\in\N}a_{n,j}
\leq
\frac{\radius{k}{k-1}+\ln2}
{\ln(1/b_j)}.
$
If $b_j=0$,  $\DKL{q_n}{\shortnominalplant{k}{k-1}}\leq \radius{k}{k-1}<\infty$ implies that $q_n\ll\shortnominalplant{k}{k-1}$, and hence $a_{n,j}=0$ for every $n\in\N$.
Since $b_j\to0$, these estimates yield~\eqref{eq_conv_an}.
The remainder of Step 1 applies unchanged.
Step 2 also applies, without the verification of the bounds involving $\delta_0$ and $\delta_1$.
\end{remark}}
\subsection{Continuity and Measurability Properties}
We give two structural properties of Problem~\ref{prob:main}: continuity of the KL divergence over the ambiguity set (Lemma~\ref{lemma:dkl_continuous}) and measurability
of the graph of the ambiguity set
(Lemma~\ref{lemma:measurable_graph}).
\begin{lemma}\label{lemma:dkl_continuous}
Pick any $(\bv{x}_{k-1},\bv{u}_k)\in \sX \times \sU$, and let $\shortplant{k}{k-1},\shortnominalplant{k}{k-1} \in \sD$. Also, let Assumption \ref{ass:pdf_bounds} hold. Then, 
\begin{equation}\label{eq:DKL_map}
\shortrefplant{k}{k-1} \mapsto \DKL{\shortplant{k}{k-1}}{\shortrefplant{k}{k-1}},
\end{equation}
is a continuous map on $\ball{k}{k-1}$ w.r.t. the $L^1(\sX)$ norm.
\end{lemma}
\begin{proof}
Pick any $(\bv{x}_{k-1},\bv{u}_k)\in \sX \times \sU$.
Since $L^1(\sX)$ is a metric space, continuity of~\eqref{eq:DKL_map} on $\ball{k}{k-1}$ follows from sequential continuity of the map \cite[Theorem 2.40]{Aliprantis2006}.
That is, we need to show that, for every $\shortrefplant{k}{k-1}\in\ball{k}{k-1}$ and every sequence $\{q_n\}_{n\in\N}\subseteq\ball{k}{k-1}$,
$
\|q_n-\shortrefplant{k}{k-1}\|_{L^1(\sX)}\longrightarrow 0
\Longrightarrow
\left|\DKL{\shortplant{k}{k-1}}{q_n}
-\DKL{\shortplant{k}{k-1}}{\shortrefplant{k}{k-1}}\right|
\longrightarrow 0.
$

Let $\{ q_n \}_{n\in\N} \subseteq \ball{k}{k-1}$ satisfy $q_n \to \shortrefplant{k}{k-1}$ in $L^1(\sX)$, for some $ \shortrefplant{k}{k-1} \in \ball{k}{k-1}$.
Following Definition~\ref{def-ratios}, we define $r_n\coloneqq q_n/\shortnominalplant{k}{k-1}$ and $\ratio{k}{k-1}\coloneqq{\shortrefplant{k}{k-1}}/{\shortnominalplant{k}{k-1}}$. Also, let $d\mu_k \coloneq
\shortnominalplant{k}{k-1} d\bv{x}_k$
and $d\nu_k \coloneq
\shortplant{k}{k-1} d\bv{x}_k$.
From Assumption \ref{ass:pdf_bounds},
we have $\nu_k \ll \mu_k$.
In addition, by Remark~\ref{remark:r_limits}, we have
$\delta_0\leq r_n,\ratio{k}{k-1}\leq\delta_1$
a.e. on $\sX$. Hence, $\ln\delta_0\leq
\ln r_n,\ln\ratio{k}{k-1}\leq\ln\delta_1$
a.e. on $\sX$.
Moreover, from Assumption \ref{ass:pdf_bounds},
$\ln (\shortplant{k}{k-1}/
\shortnominalplant{k}{k-1})$
is integrable with respect to $\nu_k$.  We now use the identities
$\DKL{\shortplant{k}{k-1}}{\shortrefplant{k}{k-1}}
= \DKL{\shortplant{k}{k-1}}{\shortnominalplant{k}{k-1}}
- \int_{\sX} \shortplant{k}{k-1}
\ln \ratio{k}{k-1} d\bv{x}_k$
and
$\DKL{\shortplant{k}{k-1}}{q_n}
= \DKL{\shortplant{k}{k-1}}{\shortnominalplant{k}{k-1}}
- \int_{\sX} \shortplant{k}{k-1}
\ln r_n d\bv{x}_k$.
Since, by Assumption~\ref{ass:pdf_bounds},
$\DKL{\shortplant{k}{k-1}}{\shortnominalplant{k}{k-1}}
< \infty$
and the logarithms of the likelihood ratios
are bounded a.e. on $\sX$, both
$\DKL{\shortplant{k}{k-1}}{\shortrefplant{k}{k-1}}$
and $\DKL{\shortplant{k}{k-1}}{q_n}$ are finite. Subtracting the two identities yields
\begin{align}\nonumber
& \left| \DKL{\shortplant{k}{k-1}}{q_n} - \DKL{\shortplant{k}{k-1}}{\shortrefplant{k}{k-1}} \right|  \\ \nonumber
& \qquad \leq \int_\sX \shortplant{k}{k-1} \left|\ln r_n- \ln \ratio{k}{k-1}\right| d\bv{x}_k \\
& \qquad \leq \frac{1}{\delta_0} \int_\sX \shortplant{k}{k-1} \left|r_n- \ratio{k}{k-1}\right| d\bv{x}_k, \label{eq:cont_dkl}
\end{align}
where the last inequality follows from Lipschitz continuity of the logarithm on the compact interval $[\delta_0,\delta_1]$ with Lipschitz constant $1/\delta_0$. By Definition~\ref{def-ratios},
$\|r_n-\ratio{k}{k-1}\|_{L^1(\sX,\mu_k)}
=\|q_n-\shortrefplant{k}{k-1}\|_{L^1(\sX)}\to0$.
Moreover, $|r_n-\ratio{k}{k-1}|\leq\delta_1-\delta_0$
a.e. on $\sX$. Hence, since $\nu_k\ll\mu_k$,
Lemma~\ref{lemma:aux:appendix} yields
\begin{equation}\label{eq:DKL_pq}
\int_\sX \shortplant{k}{k-1} \left|r_n- \ratio{k}{k-1}\right| d\bv{x}_k \longrightarrow 0,
\end{equation}
which, together with~\eqref{eq:cont_dkl} yields the desired conclusion.
\end{proof}

\begin{lemma}\label{lemma:measurable_graph}
Let Assumption~\ref{ass:density_measurability} hold.
Consider $\ball{k}{k-1}$ in Definition~\ref{def:ambiguity_set} and the set-valued map
$\sX\times\sU\rightrightarrows L^1(\sX)$
defined, for each $(\bv{x}_{k-1},\bv{u}_k)
\in\sX\times\sU$, as
$$
(\bv{x}_{k-1},\bv{u}_k) \mapsto \ball{k}{k-1}\subseteq \sD \subseteq L^1(\sX).
$$ 
Then, its graph
\begin{align}\nonumber
\operatorname{graph}\bigl(\ball{k}{k-1}\bigr)
= \bigl\{&
\bigl((\bv{x}_{k-1},\bv{u}_k),
\shortrefplant{k}{k-1}\bigr):\\ \nonumber
&(\bv{x}_{k-1},\bv{u}_k)\in\sX\times\sU,\\ \label{eq_def_graph_ball}
&\shortrefplant{k}{k-1}\in\ball{k}{k-1}
\bigr\},
\end{align}
{satisfies $\operatorname{graph}(\ball{k}{k-1})
\in\Borel(\sX\times\sU)\otimes
\Borel(L^1(\sX))$}.
\end{lemma}
\begin{proof}
From Definition~\ref{def:ambiguity_set}, the graph is the intersection of three sets:
(i) $\Big\{\left((\bv{x}_{k-1},\bv{u}_k),\shortrefplant{k}{k-1}\right):(\bv{x}_{k-1},\bv{u}_k)\in\sX\times\sU, \shortrefplant{k}{k-1} \in \widetilde{\sD}(\radiusBV{k}{k-1}) \Big\}$; (ii) $\Big\{\left((\bv{x}_{k-1},\bv{u}_k),\shortrefplant{k}{k-1}\right) : (\bv{x}_{k-1},\bv{u}_k)\in\sX\times\sU, \shortrefplant{k}{k-1}\in \sD, \DKL{\shortrefplant{k}{k-1}}{\shortnominalplant{k}{k-1}} \le \radius{k}{k-1} \Big\}$; (iii) $\Big\{
\left((\bv{x}_{k-1},\bv{u}_k),
\shortrefplant{k}{k-1}\right):
(\bv{x}_{k-1},\bv{u}_k)\in\sX\times\sU,
\shortrefplant{k}{k-1}\in\sD,
\delta_0\shortnominalplant{k}{k-1}
\leq\shortrefplant{k}{k-1}
\leq\delta_1\shortnominalplant{k}{k-1}
\text{ a.e. on }\sX
\Big\}$.
We establish measurability by showing that each of the sets belongs to
$\Borel (\sX \times \sU) \otimes  \Borel(L^1(\sX))$.

\noindent {\bf Step 1.}
From the definition of $\widetilde{\sD}$, we have that $\shortrefplant{k}{k-1} \in \widetilde{\sD}(\radiusBV{k}{k-1})$ if and only if $\shortrefplant{k}{k-1}\in\sD$ and $|D\shortrefplant{k}{k-1}|(\sX)\leq\radiusBV{k}{k-1}$.
To show that $\sD$ is closed in $L^1(\sX)$, let $\{q_n\}_{n\in\N}\subseteq\sD$ converge to $q$ in $L^1(\sX)$.
Since $q_n\geq0$ a.e., we have $\int_{\{q<0\}}|q|\,d\bv{x}_k \leq\|q-q_n\|_{L^1}\to0$.
Hence, $q\geq0$ a.e.
Moreover, by continuity of the integral with respect to $L^1$ convergence,
$\int_{\sX}q\,d\bv{x}_k=\lim_{n\to\infty}\int_{\sX}q_n\,d\bv{x}_k=1$.
Thus, $q\in\sD$, showing that $\sD$ is closed and hence Borel in $L^1(\sX)$.

Recall from the proof of Lemma~\ref{lem:compactness} that the total variation is lower semicontinuous with respect to $L^1(\sX)$ convergence.
Hence, the map $\shortrefplant{k}{k-1}\mapsto |D\shortrefplant{k}{k-1}|(\sX)$ is Borel measurable.
Since $\sD$ is a Borel subset of $L^1(\sX)$ and, by Definition~\ref{def:ambiguity_set}, $\radiusBV{k}{k-1}$ is finite and Borel measurable,
the set in (i) belongs to $\Borel(\sX\times\sU)\otimes\Borel(L^1(\sX))$.

\noindent {\bf Step 2.}
Consider, on $(\sX \times \sU)\times \sD$, the map
\begin{equation}\label{eq:map_step2}
\left((\bv{x}_{k-1},\bv{u}_k),\shortrefplant{k}{k-1}\right) \mapsto \DKL{\shortrefplant{k}{k-1}}{\shortnominalplant{k}{k-1}}.
\end{equation}
Since convergence of probability densities in $L^1(\sX)$ implies weak convergence of the corresponding probability measures, the joint lower semicontinuity of the KL divergence with respect to weak convergence~\cite[Lemma 1.4.3(b)]{DupuisEllis1997}
implies that $\DKL{\shortrefplant{k}{k-1}}{\shortnominalplant{k}{k-1}}$ is jointly lower semicontinuous, and hence Borel measurable, on $\sD\times\sD$, endowed with the product of the $L^1(\sX)$-norm topologies.

Since $L^1(\sX)$ is a separable metric space, $\sD$, endowed with its relative topology, is also a separable metric space. Hence,
$\Borel(\sD\times\sD)=\Borel(\sD)\otimes\Borel(\sD)$. From Assumption~\ref{ass:density_measurability}, the map $(\bv{x}_{k-1},\bv{u}_k)\mapsto \shortnominalplant{k}{k-1}$ is Borel measurable with values in $\sD$.
Hence, by measurability under composition, the map in~\eqref{eq:map_step2} is measurable with respect to $\Borel(\sX\times\sU)\otimes\Borel(\sD)$.
Since $\radius{k}{k-1}$ is measurable by Definition~\ref{def:ambiguity_set} and $\sD$ is a Borel subset of $L^1(\sX)$ (Step 1), the set in (ii) belongs to $\Borel(\sX\times\sU)\otimes\Borel(L^1(\sX))$.

\noindent{\bf Step 3.}
The bounds imposed through $\delta_0$ and $\delta_1$ in Definition~\ref{def:ambiguity_set} are equivalent to
\begin{align*}
&\int_{\sX}
\max\{0,\delta_0\shortnominalplant{k}{k-1}
-\shortrefplant{k}{k-1}\}\,d\bv{x}_k=0,\\
&\int_{\sX}
\max\{0,\shortrefplant{k}{k-1}
-\delta_1\shortnominalplant{k}{k-1}\}
\,d\bv{x}_k=0.
\end{align*}
The equivalence follows from the fact that a nonnegative measurable function has zero integral if and only if it is zero a.e.
Moreover, both integrals are jointly Lipschitz continuous with respect to $\shortrefplant{k}{k-1}$ and $\shortnominalplant{k}{k-1}$ in the $L^1(\sX)$-norm topology, since $z\mapsto\max\{0,z\}$ is $1$-Lipschitz continuous.
By Assumption~\ref{ass:density_measurability}, the map $(\bv{x}_{k-1},\bv{u}_k)\mapsto \shortnominalplant{k}{k-1}$ is Borel measurable.
Hence, by composition, both integrals are measurable with respect to
$\Borel(\sX\times\sU)\otimes \Borel(L^1(\sX))$.
Since $\sD$ is a Borel subset of $L^1(\sX)$ (Step 1) and $\{0\}$ is closed in $\R$, the set in (iii)
belongs to $\Borel(\sX\times\sU)\otimes \Borel(L^1(\sX))$.
\end{proof}
\subsection{Worst-Case Generative Models}
We characterize certain properties of the adversarial density in Problem~\ref{prob:main}. We show that the pointwise maximizers of the KL
divergence can be selected measurably (Lemma~\ref{lem:measurable_maximization}) and that these maximizers define a jointly Borel measurable conditional pdf
(Lemma~\ref{lem:measurable_worst_case}).
\begin{lemma}\label{lem:measurable_maximization}
Let Assumption~\ref{ass:density_measurability} hold. Pick any $\bv{x}_{k-1}\in\sX$, and let Assumption~\ref{ass:pdf_bounds} hold for every
$\bv{u}_k\in\sU$.
Then:
\begin{enumerate}
\renewcommand{\theenumi}{(\roman{enumi})}
\renewcommand{\labelenumi}{\theenumi}
\item the optimal value function
\begin{equation*}
v(\bv{u}_k)\coloneqq
\max_{\shortrefplant{k}{k-1}\in\ball{k}{k-1}}
\DKL{\shortplant{k}{k-1}}{\shortrefplant{k}{k-1}}
\end{equation*}
is finite and Borel measurable;
\item there exists a Borel measurable selector $s:\sU\to L^1(\sX)$ such that $s(\bv{u}_k)\in\ball{k}{k-1}$ and $\DKL{\shortplant{k}{k-1}}{s(\bv{u}_k)} =v(\bv{u}_k)$ for every $\bv{u}_k\in\sU$.
\end{enumerate}
\end{lemma}
\begin{proof}
\emph{Item (i):} following Definition~\ref{def:ambiguity_set} and
Lemma~\ref{lem:compactness}, $\ball{k}{k-1}$ is nonempty and compact for every $\bv{u}_k\in\sU$.
Moreover, by Lemma~\ref{lemma:measurable_graph}, fixing $\bv{x}_{k-1}$ in~\eqref{eq_def_graph_ball} yields the graph of the map $\bv{u}_k\mapsto\ball{k}{k-1}$, with
$\operatorname{graph}(\ball{k}{k-1})
\in\Borel(\sU)\otimes\Borel(L^1(\sX))$.  From Assumption~\ref{ass:pdf_bounds}, $\DKL{\shortplant{k}{k-1}}{\shortrefplant{k}{k-1}}$ is finite on $\ball{k}{k-1}$ and, by Lemma~\ref{lemma:dkl_continuous}, it is continuous with respect to $\shortrefplant{k}{k-1}$ on $\ball{k}{k-1}$.
Hence, by the Weierstrass theorem (Theorem~\ref{Theo_Weierstrass}), the maximum defining $v(\bv{u}_k)$ is attained and finite for every $\bv{u}_k\in\sU$. Also, recall from the proof of Lemma~\ref{lemma:measurable_graph} that the KL divergence is jointly Borel measurable on $\sD\times\sD$.
Since, by Assumption~\ref{ass:density_measurability}, the map $\bv{u}_k\mapsto\shortplant{k}{k-1}$ is Borel measurable, the map
\begin{equation*}
(\bv{u}_k,\shortrefplant{k}{k-1})\mapsto
\DKL{\shortplant{k}{k-1}}{\shortrefplant{k}{k-1}}
\end{equation*}
is Borel measurable on $\operatorname{graph}(\ball{k}{k-1})$.

To establish Borel measurability of $v$, it suffices to show that $\{\bv{u}_k\in\sU:v(\bv{u}_k)\geq a\}$ is Borel for every $a\in\R$.
To this aim, pick any $a\in\R$ and define  $H_a:\sU\rightrightarrows L^1(\sX)$ as
\begin{equation*}
\begin{aligned}
H_a(\bv{u}_k)\coloneqq\bigl\{&
\shortrefplant{k}{k-1}\in\ball{k}{k-1}:\\
&\DKL{\shortplant{k}{k-1}}
{\shortrefplant{k}{k-1}}\geq a\bigr\}.
\end{aligned}
\end{equation*}
Since the maximum defining $v$ is attained, we have
\begin{equation*}
\begin{aligned}
\{\bv{u}_k\in\sU:v(\bv{u}_k)\geq a\}
&=\{\bv{u}_k\in\sU:H_a(\bv{u}_k)\neq\emptyset\}\\
&=\operatorname{proj}_{\sU}
(\operatorname{graph}(H_a)).
\end{aligned}
\end{equation*}
By continuity of the KL divergence with respect to $\shortrefplant{k}{k-1}$, $H_a(\bv{u}_k)$ is a closed subset of $\ball{k}{k-1}$ and hence compact. Moreover, by definition of $H_a$ and the Borel measurability of both $\operatorname{graph}(\ball{k}{k-1})$
and the KL divergence on this graph, we have $\operatorname{graph}(H_a) \in\Borel(\sU)\otimes\Borel(L^1(\sX))$. Since $\sU$ is a Borel subset of $\R^{\dimu}$ and $L^1(\sX)$ is a separable Banach space, by Theorem~\ref{Theo_Berge-Aumann}(i),
$\operatorname{proj}_{\sU}(\operatorname{graph}(H_a))
\in\Borel(\sU)$.
Hence, $\{\bv{u}_k\in\sU:v(\bv{u}_k)\geq a\}$ is Borel for every $a\in\R$, showing that $v$ is Borel measurable.

\emph{Item (ii):}
Consider the set of maximizers
\begin{equation*}
\begin{aligned}
M(\bv{u}_k)\coloneqq\bigl\{&
\shortrefplant{k}{k-1}\in\ball{k}{k-1}:\\
&\quad\DKL{\shortplant{k}{k-1}}{\shortrefplant{k}{k-1}}
=v(\bv{u}_k)\bigr\}.
\end{aligned}
\end{equation*}
By attainment of the maximum and continuity of the KL divergence with respect to $\shortrefplant{k}{k-1}$, $M(\bv{u}_k)$ is a nonempty closed subset of $\ball{k}{k-1}$ and hence compact.
Moreover, by Borel measurability of $\operatorname{graph}(\ball{k}{k-1})$, the KL divergence on this graph and $v$, we have $\operatorname{graph}(M) \in\Borel(\sU)\otimes\Borel(L^1(\sX))$.
Hence, by Theorem~\ref{Theo_Berge-Aumann}(ii), there exists a Borel measurable selector $s:\sU\to L^1(\sX)$ such that $s(\bv{u}_k)\in M(\bv{u}_k)$ for every $\bv{u}_k\in\sU$, proving the claim.
\end{proof}
\begin{lemma}\label{lem:measurable_worst_case}
Let the assumptions of Lemma~\ref{lem:measurable_maximization} hold and let $s$ be as in item (ii).
Then, there exists a conditional pdf $\optimalshortrefplant{k}{k-1}
\coloneqq q_k^\ast(\bv{x}_k\mid \bv{x}_{k-1},\bv{u}_k)$
such that the map $(\bv{x}_k,\bv{u}_k)\mapsto \optimalshortrefplant{k}{k-1}$ is Borel measurable and
$q_k^\ast(\cdot\mid\bv{x}_{k-1},\bv{u}_k) =s(\bv{u}_k)$
in $L^1(\sX)$ for every $\bv{u}_k\in\sU$.
\end{lemma}
\begin{proof} The proof is constructive and relies on
approximating the selected densities by their
averages over balls of decreasing radii. By Lemma~\ref{lem:measurable_maximization}(ii), $s:\sU\to L^1(\sX)$ is Borel measurable and $s(\bv{u}_k)\in\sD$ for every $\bv{u}_k\in\sU$. For each integer $n\geq1$, let $B_n(\bv{x}_k)$ denote the open
ball of radius $1/n$ centered at $\bv{x}_k$ in $\R^{\dimx}$ and let $|B_n|$ denote its Lebesgue measure.
Consider the map $A_n:\sX\times L^1(\sX)\to\R$ defined by
\begin{equation*}
A_n(\bv{x}_k,f)\coloneqq
\frac{1}{|B_n|}
\int_{B_n(\bv{x}_k)\cap\sX}f(\bv{z})\,d\bv{z}.
\end{equation*}
Let $\tilde f$ denote the zero extension of $f$
outside $\sX$. We note that
$A_n(\bv{x}_k,f)= (\tilde f*\mathbbm{1}_{B_n(\bv{0})})(\bv{x}_k)/|B_n|$.
Since $\tilde f\in L^1(\R^{\dimx})$ and
$\mathbbm{1}_{B_n(\bv{0})}\in L^\infty(\R^{\dimx})$,
by~\cite[Proposition~8.8]{folland1999real},
$A_n(\cdot,f)$ is continuous.
Moreover, since
\begin{equation*}
|A_n(\bv{x}_k,f)-A_n(\bv{x}_k,g)|
\leq\frac{\|f-g\|_{L^1}}{|B_n|},
\end{equation*}
for every $\bv{x}_k\in\sX$ and
$f,g\in L^1(\sX)$, $A_n$ is jointly continuous.
Since $\sX$ and $L^1(\sX)$ are separable metric spaces,
continuity of $A_n$ and Borel measurability of $s$
ensure that the map $(\bv{x}_k,\bv{u}_k)\mapsto A_n(\bv{x}_k,s(\bv{u}_k))$
is Borel measurable. Moreover, since $s(\bv{u}_k)\in\sD$,
the map is nonnegative. For every $\bv{u}_k\in\sU$,
the zero extension of $s(\bv{u}_k)$ outside $\sX$
belongs to $L^1(\R^{\dimx})$. Since
$A_n(\cdot,s(\bv{u}_k))$ gives the averages of this
zero extension over balls of radius $1/n$, the
Lebesgue Differentiation
Theorem~\cite[second limit in Theorem~3.21]{folland1999real}
yields
\begin{equation}\label{eq:convergence}
A_n(\cdot,s(\bv{u}_k))
\longrightarrow s(\bv{u}_k)
\quad\mbox{a.e. on $\sX$}.
\end{equation}
Given $\bv{x}_{k-1}$, we then define
\begin{equation*}
q_k^\ast(\bv{x}_k\mid\bv{x}_{k-1},\bv{u}_k)
\coloneqq
\liminf_{n\to\infty}A_n(\bv{x}_k,s(\bv{u}_k)),
\end{equation*}
with any infinite values replaced by zero.
By Borel measurability and nonnegativity of the averages, the resulting map $(\bv{x}_k,\bv{u}_k)\mapsto \optimalshortrefplant{k}{k-1}$ is Borel measurable and nonnegative.
Moreover, from~\eqref{eq:convergence} we have that for every $\bv{u}_k\in\sU$, $q_k^\ast(\cdot\mid\bv{x}_{k-1},\bv{u}_k)
=s(\bv{u}_k)$ in $L^1(\sX)$. Since $s(\bv{u}_k)\in\sD$, we have
$\int_{\sX}\optimalshortrefplant{k}{k-1} \,d\bv{x}_k=1$ for every $\bv{u}_k\in\sU$.
Thus, $\optimalshortrefplant{k}{k-1}$ is a conditional pdf with the desired properties.
\end{proof}

\subsection{Proof of Theorem~\ref{theo-swap}}\label{app:theorema:theo-swap}
Pick any $\bv{x}_{k-1}\in\sX$.
By Lemma~\ref{lem:measurable_maximization}, the optimal value function $v$ is finite and Borel measurable and there exists a Borel measurable selector $s:\sU\to L^1(\sX)$ such that, for every $\bv{u}_k\in\sU$, $s(\bv{u}_k)\in\ball{k}{k-1}$ and $\DKL{\shortplant{k}{k-1}}{s(\bv{u}_k)} =v(\bv{u}_k)$.
Moreover, by Lemma~\ref{lem:measurable_worst_case},
there exists a conditional pdf $\optimalshortrefplant{k}{k-1}$ such that the map $(\bv{x}_k,\bv{u}_k)\mapsto
\optimalshortrefplant{k}{k-1}$ is Borel measurable
and $q_k^\ast(\cdot\mid\bv{x}_{k-1},\bv{u}_k)
=s(\bv{u}_k)$ in $L^1(\sX)$ for every $\bv{u}_k\in\sU$.
Hence, $\optimalshortrefplant{k}{k-1} \in\ball{k}{k-1}$ and
\begin{equation*}
\begin{aligned}
&\DKL{\shortplant{k}{k-1}}
{\optimalshortrefplant{k}{k-1}}\\
&\qquad =
\max_{\shortrefplant{k}{k-1}\in\ball{k}{k-1}}
\DKL{\shortplant{k}{k-1}}{\shortrefplant{k}{k-1}}
=v(\bv{u}_k),
\end{aligned}
\end{equation*}
for every $\bv{u}_k\in\sU$.

We now show~\eqref{eq:swapped}.
Let $\shortpolicy{k}{k-1}\in\sD$ be arbitrary and consider any admissible conditional pdf $\shortrefplant{k}{k-1}$.
To show that the expectation in~\eqref{eq:swapped}
is well defined, note that, by joint Borel measurability
of the conditional pdf $\shortrefplant{k}{k-1}$
and Tonelli's theorem, the map $\bv{u}_k\mapsto
\int_{\sX} \left|\shortrefplant{k}{k-1}-f(\bv{x}_k)\right|
\,d\bv{x}_k$ is Borel measurable for every $f\in\sD$.
By separability of $\sD$, every open subset of $\sD$
is a countable union of $L^1(\sX)$ balls in $\sD$.
Thus, measurability of these distances implies that the map
$\bv{u}_k\mapsto\shortrefplant{k}{k-1}$ is Borel measurable in the $L^1(\sX)$-norm.
By Assumption~\ref{ass:density_measurability} and the joint Borel measurability of the KL
divergence established in the proof of Lemma~\ref{lemma:measurable_graph}, the map
$\bv{u}_k\mapsto
\DKL{\shortplant{k}{k-1}}{\shortrefplant{k}{k-1}}$ is Borel measurable.
Since the KL divergence is nonnegative, its expectation with respect to $\shortpolicy{k}{k-1}$ is well defined, possibly taking the value $+\infty$.

By pointwise optimality of $\optimalshortrefplant{k}{k-1}$, we have
$\DKL{\shortplant{k}{k-1}}{\shortrefplant{k}{k-1}}
\leq
\DKL{\shortplant{k}{k-1}}{\optimalshortrefplant{k}{k-1}}
=v(\bv{u}_k)$ for every $\bv{u}_k\in\sU$.
Taking the expectation with respect to
$\shortpolicy{k}{k-1}$ yields 
$\E_{\shortpolicy{k}{k-1}}\left[
\DKL{\shortplant{k}{k-1}}{\shortrefplant{k}{k-1}}
\right] \leq
\E_{\shortpolicy{k}{k-1}}\left[
\DKL{\shortplant{k}{k-1}}{\optimalshortrefplant{k}{k-1}}
\right] =
\E_{\shortpolicy{k}{k-1}}[v(\bv{u}_k)]$.
Since $\optimalshortrefplant{k}{k-1}$ is itself an admissible conditional pdf, the upper bound is attained, establishing~\eqref{eq:swapped}.
Finally, since $\optimalshortrefplant{k}{k-1}$ was constructed independently of the choice of $\shortpolicy{k}{k-1}$, the result holds for every $\shortpolicy{k}{k-1}\in\sD$.
\hfill$\blacksquare$

\subsection{Proof of Lemma~\ref{lemma:C-compact}}\label{app:lemma:C-compact}
Pick any $(\bv{x}_{k-1},\bv{u}_k)\in\sX\times\sU$.
By Definition~\ref{def:ambiguity_set}, $\shortnominalplant{k}{k-1}\in\ball{k}{k-1}$.
Therefore, by Definition~\ref{def-ratios}, $\ratio{k}{k-1}=1$ belongs to $\sR$.
This shows that $\sR$ is nonempty.
Let $r:\ball{k}{k-1}\to \sR$ be the map associating each $\shortrefplant{k}{k-1}\in\ball{k}{k-1}$ with its likelihood ratio in Definition~\ref{def-ratios}.
By Definitions~\ref{def:ambiguity_set} and~\ref{def-ratios},
$\shortrefplant{k}{k-1}=
r(\shortrefplant{k}{k-1})
\shortnominalplant{k}{k-1}$
a.e. on $\sX$.
Hence, for any $q_1,q_2\in\ball{k}{k-1}$,
\begin{align*}
\|r(q_1)-r(q_2)\|_{L^1(\sX,\mu_k)}
&=\int_{\sX}|r(q_1)-r(q_2)|
\shortnominalplant{k}{k-1}\,d\bv{x}_k\\
&=\|q_1-q_2\|_{L^1(\sX)}.
\end{align*}
Thus, $r$ is Lipschitz continuous on $\ball{k}{k-1}$ with constant one, hence, continuous.
Since $\ball{k}{k-1}$ is compact in $L^1(\sX)$ by Lemma~\ref{lem:compactness}, its image $\sR=r(\ball{k}{k-1})$ is compact in $L^1(\sX,\mu_k)$~\cite[Proposition 4.26]{folland1999real}.
Finally, since $\ball{k}{k-1}$ is convex by Lemma~\ref{lem:compactness} and $r$ is affine and therefore preserves convex combinations, $\sR$ is convex.
\hfill$\blacksquare$

\subsection{Proof of Lemma~\ref{lem:phi_continuity}}\label{app:lem:phi_continuity}

\emph{Item~\ref{lem:phi_continuity-1}:}
We first show that $\phi_k$ is finite on $\sR$.
By Remark \ref{remark:r_limits}, $\delta_0\leq \ratio{k}{k-1}\leq\delta_1$, a.e. on $\sX$, for every $\ratio{k}{k-1}\in\sR$.
Thus, $\ln \delta_0\leq \ln \ratio{k}{k-1}\leq \ln \delta_1$ a.e. on $\sX$.
Since $\shortplant{k}{k-1}$ is a
probability density, $\phi_k$ is finite on $\sR$.

To establish the continuity of $\phi_k$ on $\sR$, pick any $\{ \ratio{k}{k-1}^n \}_{n\in\N}\subseteq\sR$ such that $\ratio{k}{k-1}^n \to \ratio{k}{k-1}\in\sR$ in $L^1(\sX,\mu_k)$. 
Since $L^1(\sX,\mu_k)$ is a metric space and the sequence is arbitrary, it suffices to show that $\phi_k(\ratio{k}{k-1}^n)\longrightarrow\phi_k(\ratio{k}{k-1})$.
Thus, note that $\delta_0 \le \ratio{k}{k-1}^n, \ratio{k}{k-1}\le \delta_1$ a.e.
Moreover, since the logarithm is Lipschitz continuous on $[\delta_0,\delta_1]$, we have 
$|\ln \ratio{k}{k-1}^n-\ln \ratio{k}{k-1}| \leq \frac{1}{\delta_0}|\ratio{k}{k-1}^n-\ratio{k}{k-1}|$, a.e.
Hence, $|\phi_k(\ratio{k}{k-1}^n)-\phi_k(\ratio{k}{k-1})| {\leq}
\frac{1}{\delta_0}
\int_{\sX} \shortplant{k}{k-1} |\ratio{k}{k-1}^n-\ratio{k}{k-1}|d\bv{x}_k$.
Next, we show that the integral on the right-hand side of the inequality above converges to zero.
Indeed, $|\ratio{k}{k-1}^n-\ratio{k}{k-1}| \le \delta_1-\delta_0$ a.e. on $\sX$. 
Next, we apply Lemma~\ref{lemma:aux:appendix} with: 
(i) probability measures $\mu$ and $\nu$, defined by $d\mu=\shortnominalplant{k}{k-1}\,d\bv{x}_k$ and $d\nu=\shortplant{k}{k-1}\,d\bv{x}_k$, with $\nu\ll\mu$ by Assumption~\ref{ass:pdf_bounds}; (ii) $f=\ratio{k}{k-1}$ and $f_n=\ratio{k}{k-1}^n$. All assumptions of Lemma~\ref{lemma:aux:appendix} are satisfied and hence
$\int_{\sX} \shortplant{k}{k-1} |\ratio{k}{k-1}^n-\ratio{k}{k-1}|d\bv{x}_k\longrightarrow0$.
Thus, $\phi_k(\ratio{k}{k-1}^n)\longrightarrow\phi_k(\ratio{k}{k-1})$, showing that $\phi_k$ is continuous on $\sR$ with respect to the $L^1(\sX,\mu_k)$ norm. Moreover, since $\sR$ is nonempty and compact by Lemma~\ref{lemma:C-compact}, and $\phi_k$ is continuous on $\sR$, Theorem~\ref{Theo_Weierstrass} implies that Problem~\ref{problem_main} admits at least one global minimizer.

\emph{Item~\ref{lem:phi_continuity-2}:} 
We establish the lower bound of $\phi_k(\ratio{k}{k-1})$.
From Remark~\ref{remark:r_limits}, $\ratio{k}{k-1}\geq \delta_0$ a.e.
Hence, $\ln \ratio{k}{k-1} \geq \ln \delta_0$ a.e.
Since $\shortplant{k}{k-1}\geq0$
and is a probability density, we obtain
$\phi_k (\ratio{k}{k-1}) = \int_{\sX} \shortplant{k}{k-1}\ln \ratio{k}{k-1} d \bv{x}_k
 \geq \ln \delta_0 \int_{\sX} \shortplant{k}{k-1} d \bv{x}_k = \ln \delta_0$,
which completes the proof.\hfill$\blacksquare$

\subsection{Proof of Lemma~\ref{lem:phi_properties}}\label{app:lem:phi_properties}

\emph{Item~\ref{lem:phi_properties-2}:}
We first compute the directional derivative of $\phi_k$ along an arbitrary direction.
Consider  $\ratio{k}{k-1},\sratio{k}{k-1}\in\sR$.
Since $\sR$ is convex (Lemma~\ref{lemma:C-compact}), $\ratio{k}{k-1}+t(\sratio{k}{k-1}-\ratio{k}{k-1})=(1-t)\ratio{k}{k-1}+t\sratio{k}{k-1}\in\sR$, for all $t\in[0,1]$.
Moreover, by Remark~\ref{remark:r_limits}, since both $\ratio{k}{k-1}$ and $\sratio{k}{k-1}$
are bounded below by $\delta_0$, we have $\ratio{k}{k-1}+t(\sratio{k}{k-1}-\ratio{k}{k-1}) \geq \delta_0$ a.e. on $\sX$.
For each $t\in(0,1]$, by the definition of $\phi_k$ in 
Problem \ref{problem_main}, we have
\begin{align}\nonumber
& \frac{\phi_k \left(\ratio{k}{k-1} 
+t(\sratio{k}{k-1}-\ratio{k}{k-1})\right) 
-\phi_k(\ratio{k}{k-1})}{t} \\ \label{eq_deriv_phi}
& \qquad = \int_\sX \shortplant{k}{k-1}
\frac{g(t)-g(0)}{t} d\bv{x}_k,
\end{align}
where $g(t)\coloneqq\ln\left(\ratio{k}{k-1}
+t(\sratio{k}{k-1}-\ratio{k}{k-1})\right)$, a.e. in $\sX$.
We aim to take the limit of \eqref{eq_deriv_phi} as $t\downarrow0$. In doing so, we show that 
the limit and the integral can be interchanged using the Dominated Convergence Theorem
(see \cite[Theorem~2.24]{folland1999real}). The theorem requires: {\it (a)} a.e. convergence of the integrand and {\it (b)} the existence of an integrable function, independent of $t$, bounding the absolute value of the integrand.
First, we show {\it (a)} by investigating the convergence of the integrand in~\eqref{eq_deriv_phi}.
Since $\ratio{k}{k-1}\geq\delta_0>0$ a.e., 
$g$ is differentiable at $t=0$ and, by the chain rule, $g'(0)=
\frac{\sratio{k}{k-1}-\ratio{k}{k-1}}{\ratio{k}{k-1}}$.
Hence, by the definition of the derivative, we have
$\frac{g(t)-g(0)}{t}
\longrightarrow
\frac{\sratio{k}{k-1}-\ratio{k}{k-1}}{\ratio{k}{k-1}}$,
as $t\downarrow0$, for a.e. $\bv{x}_k\in\sX$.
We now show {\it (b)}. Since $\ratio{k}{k-1}$ and
$\ratio{k}{k-1}+t(\sratio{k}{k-1}-\ratio{k}{k-1})$
are both bounded below by $\delta_0$ a.e., the mean value
theorem yields
$\left|
\frac{g(t)-g(0)}{t}
\right|
\leq \frac{|\sratio{k}{k-1}-\ratio{k}{k-1}|}{\delta_0}$
a.e. on $\sX$.
Recalling that, by Remark~\ref{remark:r_limits},
$\left|\sratio{k}{k-1}-\ratio{k}{k-1}\right|
\leq \delta_1-\delta_0$ a.e. on $\sX$, and that
$\shortplant{k}{k-1}\geq0$, we obtain
$\shortplant{k}{k-1}\left|
\frac{g(t)-g(0)}{t}
\right|
\leq \shortplant{k}{k-1}\frac{\delta_1-\delta_0}{\delta_0}$
a.e. on $\sX$.
The right-hand side is independent of $t$ and integrable on $\sX$, since $\int_\sX \shortplant{k}{k-1}d\bv{x}_k=1$.
Having established the pointwise convergence of the integrand a.e. on $\sX$ and an integrable bound independent of $t$, we can apply the Dominated Convergence Theorem  along any sequence
$\{t_j\}_{j\in\mathbb N}\subseteq(0,1]$ such that $t_j\to0$.
Thus:
\begin{align}\nonumber
& \lim_{t\downarrow0}
\frac{\phi_k\left(\ratio{k}{k-1}
+t(\sratio{k}{k-1}-\ratio{k}{k-1})\right)
-\phi_k(\ratio{k}{k-1})}{t} \\ \nonumber
& \qquad= \lim_{t\downarrow0}\int_\sX
\shortplant{k}{k-1}
\frac{g(t)-g(0)}{t}d\bv{x}_k \\ \nonumber
& \qquad= \int_\sX \shortplant{k}{k-1}
\lim_{t\downarrow0}
\frac{g(t)-g(0)}{t}d\bv{x}_k \\ 
& \qquad= \int_{\sX}
\frac{\shortplant{k}{k-1}}{\ratio{k}{k-1}}
\left(\sratio{k}{k-1}-\ratio{k}{k-1}\right)d\bv{x}_k,\label{eq_devdiec}
\end{align}
where the last identity follows from {\em (a)}. Since (Remark~\ref{remark:r_limits}) $\sratio{k}{k-1}-\ratio{k}{k-1}\in L^\infty(\sX)$, the chain of identities in~\eqref{eq_devdiec} yields~\eqref{eq:phi_directional_dev} and~\eqref{eq:nabla_phi}.
Next, we show that $\nabla \phi_k(\ratio{k}{k-1}) \in L^1(\sX)$.
In fact, by Remark~\ref{remark:r_limits}, we have that $\ratio{k}{k-1} \geq \delta_0$ a.e., and therefore $\|\nabla \phi_k(\ratio{k}{k-1}) \|_{L^1} = \int_{\sX} \frac{\shortplant{k}{k-1}}{\ratio{k}{k-1}}  d \bv{x}_k \leq \frac{1}{\delta_0} \int_{\sX} \shortplant{k}{k-1}  d \bv{x}_k = \frac{1}{\delta_0}$.
Thus, $\nabla \phi_k(\ratio{k}{k-1}) \in L^1(\sX)$.

\emph{Item~\ref{lem:phi_properties-3}:}
Pick any two sequences $\{\ratio{k}{k-1}^n\}_{n\in\N}, \{\sratio{k}{k-1}^n\}_{n\in\N}\subseteq\sR$, such that $\ratio{k}{k-1}^n\to \ratio{k}{k-1}$ and $\sratio{k}{k-1}^n\to \sratio{k}{k-1}$ in $L^1(\sX,\mu_k)$, for some $\ratio{k}{k-1},\sratio{k}{k-1}\in \sR$.
Since $\ratio{k}{k-1}^n$ and $\sratio{k}{k-1}^n$ belong to $\sR$, from~\eqref{eq_devdiec} we have that
\begin{align}\nonumber
& \Bigl|\bigl\langle
\nabla\phi_k(\ratio{k}{k-1}^n),
\sratio{k}{k-1}^n-\ratio{k}{k-1}^n
\bigr\rangle \\ \nonumber
& \qquad -
\bigl\langle
\nabla\phi_k(\ratio{k}{k-1}),
\sratio{k}{k-1}-\ratio{k}{k-1}
\bigr\rangle\Bigr| \\ \nonumber
& \qquad = \left| \int_{\sX} \shortplant{k}{k-1} \left(  \frac{\sratio{k}{k-1}^n}{\ratio{k}{k-1}^n}-\frac{\sratio{k}{k-1}}{\ratio{k}{k-1}} \right) d \bv{x}_k \right|\\ \label{eq:phi_grad_main}
& \qquad\leq \int_{\sX} \shortplant{k}{k-1}  \left| \frac{\sratio{k}{k-1}^n}{\ratio{k}{k-1}^n}-\frac{\sratio{k}{k-1}}{\ratio{k}{k-1}} \right| d \bv{x}_k,
\end{align}
where we used the definition of $\langle\cdot,\cdot\rangle$  in Section~\ref{sec:notation} and the directional derivative from the previous item. Then, note that
\begin{align*}
& \left| \frac{\sratio{k}{k-1}^n}{\ratio{k}{k-1}^n}-\frac{\sratio{k}{k-1}}{\ratio{k}{k-1}} \right| \\ \nonumber
& \qquad\leq \left| \frac{\sratio{k}{k-1}^n-\sratio{k}{k-1}}{\ratio{k}{k-1}^n} \right| + \left| \sratio{k}{k-1} \right| \left| \frac{1}{\ratio{k}{k-1}^n}-\frac{1}{\ratio{k}{k-1}} \right| \\ \nonumber
& \qquad= \frac{| \sratio{k}{k-1}^n-\sratio{k}{k-1}|}{\ratio{k}{k-1}^n} + \frac{\left| \sratio{k}{k-1} \right|| \ratio{k}{k-1}^n-\ratio{k}{k-1}|}{\ratio{k}{k-1}^n\ratio{k}{k-1}} \\
& \qquad\leq \frac{1}{\delta_0}| \sratio{k}{k-1}^n-\sratio{k}{k-1}| + \frac{\delta_1}{\delta_0^2}| \ratio{k}{k-1}^n-\ratio{k}{k-1}|,
\end{align*}
a.e. on $\sX$, where: (i) to obtain the first inequality we added and subtracted $\sratio{k}{k-1}/\ratio{k}{k-1}^n$; (ii) to obtain the other inequalities we used the triangle inequality and the bounds in Remark~\ref{remark:r_limits}.
Multiplying both sides of the above chain of inequalities by $\shortplant{k}{k-1}\geq 0$, and integrating over $\sX$ we obtain
\begin{align}\nonumber
&\int_{\sX} \shortplant{k}{k-1}  \left| \frac{\sratio{k}{k-1}^n}{\ratio{k}{k-1}^n}-\frac{\sratio{k}{k-1}}{\ratio{k}{k-1}} \right| d \bv{x}_k \\ \nonumber
&\qquad\leq \frac{1}{\delta_0} \int_{\sX} \shortplant{k}{k-1} | \sratio{k}{k-1}^n-\sratio{k}{k-1}| d\bv{x}_k \\ 
& \qquad\qquad + \frac{\delta_1}{\delta_0^2} \int_{\sX} \shortplant{k}{k-1} | \ratio{k}{k-1}^n-\ratio{k}{k-1}| d\bv{x}_k. \label{eq:convergence_sr2}
\end{align}
Also, by Remark \ref{remark:r_limits} we have $| \sratio{k}{k-1}^n-\sratio{k}{k-1}| \leq \delta_1-\delta_0$ and $| \ratio{k}{k-1}^n-\ratio{k}{k-1}| \leq \delta_1-\delta_0$ a.e. on $\sX$.
Applying Lemma~\ref{lemma:aux:appendix}
with probability measures $d\mu=d\mu_k=\shortnominalplant{k}{k-1}\,d\bv{x}_k$ and $d\nu=\shortplant{k}{k-1}\,d\bv{x}_k$, both to $(f_n,f)=(\ratio{k}{k-1}^n,\ratio{k}{k-1})$ and to $(f_n,f)=(\sratio{k}{k-1}^n,\sratio{k}{k-1})$, we obtain that both integrals on the right-hand side of~\eqref{eq:convergence_sr2} converge to zero. Hence,
\begin{equation}\label{eq:convergence_sr}
\int_{\sX} \shortplant{k}{k-1}  \left| \frac{\sratio{k}{k-1}^n}{\ratio{k}{k-1}^n}-\frac{\sratio{k}{k-1}}{\ratio{k}{k-1}} \right| d \bv{x}_k \longrightarrow 0,
\end{equation}
which combined with~\eqref{eq:phi_grad_main} yields the desired conclusion.

\emph{Item~\ref{lem:phi_properties-4}:}
Let  $\ratio{k}{k-1},\sratio{k}{k-1}\in\sR$.
Since the logarithm is concave and differentiable on $(0,\infty)$, its first-order gradient inequality
gives $\ln \sratio{k}{k-1} \leq \ln \ratio{k}{k-1} + \frac{\sratio{k}{k-1}-\ratio{k}{k-1}}{\ratio{k}{k-1}}$, a.e. on $\sX$.
In addition, by Remark~\ref{remark:r_limits}, $\delta_0\leq \ratio{k}{k-1},\sratio{k}{k-1}\leq\delta_1$ a.e. on $\sX$.
Hence, all terms in the above inequality are bounded a.e. on $\sX$.
Multiplying both sides of the concavity inequality by $\shortplant{k}{k-1}\geq0$ and integrating over $\sX$ yields, $\phi_k(\sratio{k}{k-1}) = \int_{\sX} \shortplant{k}{k-1}\ln \sratio{k}{k-1} d \bv{x}_k \leq  \int_{\sX} \shortplant{k}{k-1}\ln \ratio{k}{k-1} d \bv{x}_k  {+} \int_{\sX} \frac{\shortplant{k}{k-1}}{\ratio{k}{k-1}} ( \sratio{k}{k-1}-\ratio{k}{k-1} ) d \bv{x}_k = \phi_k(\ratio{k}{k-1}) {+} \langle \nabla\phi_k(\ratio{k}{k-1}), \sratio{k}{k-1}{-}\ratio{k}{k-1} \rangle$, proving~\eqref{eq:phi:descent}.\hfill$\blacksquare$

\bibliographystyle{IEEEtran}
\bibliography{bibliography_arXiv} 

\end{document}